\documentclass[11pt,a4paper]{article}
\usepackage[margin=26mm]{geometry}
\usepackage{amsmath,amssymb,amsthm,mathtools}
\usepackage{newtxtext,newtxmath}
\usepackage{microtype,booktabs,tabularx,array,enumitem,needspace}
\usepackage{algorithm,algpseudocode}
\usepackage{booktabs}
\usepackage{placeins}
\usepackage{caption}
\usepackage{authblk}

\algrenewcommand{\algorithmicrequire}{\textbf{Input:}}
\algrenewcommand{\algorithmicensure}{\textbf{Output:}}

\usepackage[hidelinks,unicode]{hyperref}
\usepackage[capitalise,nameinlink,noabbrev]{cleveref}
\setlist[enumerate]{itemsep=3pt,topsep=5pt}
\allowdisplaybreaks[1]
\numberwithin{equation}{section}
\newtheorem{theorem}{Theorem}
\newtheorem{lemma}[theorem]{Lemma}
\newtheorem{proposition}[theorem]{Proposition}
\newtheorem{corollary}[theorem]{Corollary}
\newtheorem{result}[theorem]{Result}
\theoremstyle{remark}
\newtheorem{remark}[theorem]{Remark}
\DeclareMathOperator{\Tr}{Tr}
\DeclareMathOperator{\Nm}{Nm}
\DeclareMathOperator{\ord}{ord}
\DeclareMathOperator{\Cl}{Cl}
\newcommand{\Z}{\mathbb Z}
\newcommand{\Q}{\mathbb Q}
\newcommand{\FF}{\mathbb F}
\newcommand{\calA}{\mathcal A}
\newcommand{\calO}{\mathcal O}
\newcommand{\Prime}{\mathsf{PRIME}}
\newcommand{\Composite}{\mathsf{COMPOSITE}}
\newcommand{\Inconclusive}{\mathsf{INCONCLUSIVE}}
\newcommand{\Verify}{\mathsf{Verify}}
\newcommand{\leg}[2]{\left(\frac{#1}{#2}\right)}

\renewcommand{\Affilfont}{\normalfont\small}
\newcommand{\comark}{,*}

\makeatletter

\renewcommand{\AB@affilsepx}{%
  \protect\\[0.65em]\protect\Affilfont
}

\renewcommand{\@maketitle}{%
  \newpage
  \null
  \vskip 0.4em
  \begin{center}%
    \let\footnote\thanks
    {\LARGE\@title\par}%
    \vskip 1.3em
    {\large\lineskip .5em
      \begin{tabular}[t]{c}
        \@author
      \end{tabular}\par}%

\vskip 0em
{\normalfont\normalsize\ttfamily
 \{zhoushiyi25,dengyp,yingshi\}@amss.ac.cn\par}%

\vskip 0.8em

{\normalfont\large\@date\par}%

  \end{center}%
  \par
  \vskip -0.3em
}
\makeatother

\title{A primality test for numbers of the form $2^sp^nR-1$}
\author[1,2\comark]{Shiyi Zhou}
\author[1,2]{Yingpu Deng}
\author[1,2]{Shi Ying}

\affil[1]{State Key Laboratory of Mathematical Sciences,
Academy of Mathematics and Systems Science,
Chinese Academy of Sciences, Beijing 100190,
People's Republic of China}

\affil[2]{School of Mathematical Sciences,
University of Chinese Academy of Sciences,
Beijing 100049, People's Republic of China}

\date{December 17, 2026}

\begin{document}
\maketitle

\begingroup
\renewcommand{\thefootnote}{\fnsymbol{footnote}}
\footnotetext[1]{Corresponding author.}
\endgroup

\begin{abstract}
We give a Lucas-type primality criterion for integers $N=FR-1$, where $F=2^s p^n$, $p\ge 5$ is a prime, $s\ge 2$, $n\ge 1$, and $R<6F-5$ is a positive integer coprime to $6p$. We prove that $N$ is prime if and only if there exist integers $x,y$ satisfying $x^2-3y^2\equiv4\pmod N$ for which the last term of a Dickson polynomial recurrence vanishes modulo $N$ and the preceding term does not. Our results settle an open question posed by Pedja. We also exhibit four composite integers satisfying the terminal congruence in the question. 
Our criterion is equivalent to the existence of an element $h$ of order $F$ in the norm-one group of $(\mathbb Z/N\mathbb Z)[t]/(t^2-3)$ such that $h^{F/2}=-1$. On prime inputs, a randomized trial produces a primality certificate with probability $\frac{p-1}{2p}$. Its expected bit complexity is $O((\log N)^2\log\log N)$. Under the extended Riemann hypothesis (ERH), a bound on generators of a ray class group yields a deterministic test of bit complexity $O((\log N)^4\log\log N)$. Only the compositeness verdict returned upon exhaustion of the search requires ERH. All other outputs are unconditionally correct. In our experiments, the deterministic algorithm typically ran much faster than its worst-case complexity bound would suggest.
\end{abstract}

\vskip 5pt


\noindent

\pagestyle{myheadings}

\thispagestyle{empty}
\baselineskip=12.875pt
\vskip 17pt

\section{Introduction}
In 1983, Adleman, Pomerance, and Rumely \cite{APR} developed a general deterministic primality test. 
Although the algorithm runs in superpolynomial time, it is still practical. Cohen and Lenstra \cite{CL} subsequently simplified this approach and then proposed the APRCL test. Agrawal, Kayal, and Saxena \cite{AKS} published a deterministic polynomial-time algorithm for general primality testing in 2004. Due to the high degree of the polynomial, the AKS method is not practical. Efficient primality tests for integers of special forms have therefore been widely studied. Many simpler primality tests have been proposed for integers $N$ for which a partial factorization of \(N-1\) or \(N+1\) is known.

A classical example is the Lucas–Lehmer test for Mersenne numbers \cite{Lehmer,Rosen}. Let \(M_p=2^p-1\), where \(p\) is an odd prime, and define
\(
u_0=4,\ u_{j+1}=u_j^2-2.
\)
Then \(M_p\) is prime if and only if
\(
u_{p-2}\equiv0\pmod{M_p}.
\)
Lucas-type primality tests based on related recurrences have also been developed for integers of the form \(kp^n-1\). For \(N=k2^n-1\), relevant
contributions include Stechkin \cite{Stechkin}, Sun \cite{Sun}, and Deng and Huang \cite{DengHuang}. Williams and Zarnke \cite{WilliamsZarnke} studied primality tests for integers of the form \(2A3^n-1\). Beyond the cases \(p=2,3\), many papers have extended the range of primes $p$ covered by such tests. See, for example,
\cite{DengLv,Sadovnik,SteinWilliams,Williams1981}. 

\subsection{Our contributions}
In this paper, we present a primality test for integers of the form $N = FR - 1$, where $F=2^sp^n$, $p \ge 5$ is a prime, $s \ge 2$, $n\ge1$,  $\gcd(R,6p)=1$ and $R < 6F-5$. Let
\[
 G_N=\{w\in(\mathbb Z/N\mathbb Z)[t]/(t^2-3)\mid w\overline w=1\},
\]
where conjugation sends $t$ to $-t$. We prove that each of the following conditions is equivalent to the primality of $N$.
\begin{enumerate}
\renewcommand{\theenumi}{(\roman{enumi})}
\renewcommand{\labelenumi}{\theenumi}
\item The last term of a recurrence sequence generated by Dickson polynomials is zero modulo $N$, whereas the preceding term is nonzero. The argument $x$ needs to be a solution to the congruence $x^2 - 3y^2 \equiv 4 \pmod N$. This criterion can be viewed as a generalization of Lucas's method.
\item There exists an element $h\in G_N$ of order $F$ such that $h^{F/2}=-1$.
\end{enumerate}
The former criterion naturally produces a randomized algorithm with a success probability \(\frac{p-1}{2p}\) on prime inputs and bit complexity \(O((\log N)^2\log\log N)\) per trial. 
The second characterization leads to a deterministic primality test. 
When $N$ is prime, $G_N$ is cyclic, so every element $h \in G_N$ 
of order $F$ satisfies $h^{F/2}=-1$. 
We construct such an element by combining two elements of 
coprime orders $2^s$ and $p^n$, respectively. 
The key step is to find a $p$-th power nonresidue $\xi$ 
in $\mathbb{F}_{N^2}^{\times}$, a problem studied by 
Buchmann and Shoup~\cite{BS}. The map $\xi \mapsto \xi/\overline{\xi}$ then yields an element of $G_N$ whose order is divisible by $p^n$. 
By adapting their approach to our setting, we obtain an explicit search bound under the Extended Riemann Hypothesis (ERH). This yields a deterministic primality test with bit complexity $O((\log N)^4 \log\log N)$. The ERH assumption is needed only to justify the compositeness
verdict returned upon exhaustion of the search. All other outputs are unconditionally correct.

\subsection{The original question}
The paper is motivated by a question posed by Pedja on
MathOverflow \cite{Pedja}. Now we restate the problem. For $j\ge0$, define
\begin{equation}\label{eq:PP}
  P_j(X)=2^{-j}
  \left(
    \left(X-\sqrt{X^2-4}\right)^j
    +
    \left(X+\sqrt{X^2-4}\right)^j
  \right).
\end{equation}
Assume
\begin{equation}\label{eq:original-input}
 \begin{gathered}
 N=8kp^n-1,\qquad k>0,\qquad 3\nmid k,\\
 p\ne3\text{ prime},\qquad n>2,\qquad 8k<p^n.
 \end{gathered}
\end{equation}
Consider the sequence
\begin{equation}\label{eq:se}
S_0=P_{2kp^2}(4),\ \ \ S_i=P_p(S_{i-1})\ \ \text{for}\ 1\le i\le n-2.
\end{equation} 
Pedja asked whether the assertion $N\text{ is prime}$ is equivalent to the congruence $S_{n-2}\equiv0\pmod N$.
The MathOverflow user mathlove subsequently proved the forward
direction.

We show that the converse fails in general and give an intuitive explanation. Recall that \(G_N=\left\{w\in(\mathbb Z/N\mathbb Z)[t]/(t^2-3):w\overline w=1\right\}\). Set $\varepsilon=2+t \in G_N$. For a prime divisor \(q\) of \(N\),
let \(d_q\) denote the order of \(\varepsilon\) 
in \(G_q\). Note that the congruence $S_{n-2}\equiv 0\pmod N$ implies
that $d_q$ contains the full power of $2$ dividing $N+1$
for every prime divisor $q$ of $N$. When \(p=2\), this forces $q$ to be large enough, which is sufficient to prove that \(N\)
is prime. However, for odd \(p\), the terminal congruence alone does not ensure that a high power of \(p\) divides this order. Indeed, we can give a counterexample in which $N$ is composite and satisfies \(S_{n-2}\equiv0\pmod N\). This observation motivates us to add the condition $S_{n-3}\not\equiv0\pmod N$. Together with $S_{n-2}\equiv 0\pmod N$, this additional condition ensures that $d_q$ contains the full power of $p$
dividing $N+1$ for at least one prime divisor $q$ of $N$,
yielding a sufficient condition for the primality of $N$. Finally, by allowing the argument of the recurrence sequence to vary, we obtain a necessary and sufficient condition for a larger family of integers $N$.

\subsection{Paper organization}
This paper is organized as follows. 
After collecting the necessary preliminaries in Section~\ref{sec:preliminaries}, we prove the two criteria in Section~\ref{sec:criterion}, resolve Pedja's question in Section~\ref{sec:original}, and present the algorithms and experiments in Sections~\ref{sec:arithmetic} and~\ref{sec:Experiments}, respectively.

\section{Preliminaries}
\label{sec:preliminaries}
In this section, we introduce notation and present several lemmas that will be used later. 

For a prime \(q\) and a nonzero integer $a$, let \(v_q(a)\) denote the exponent $e$ such that \(q^e\mid a\) but $q^{e+1}\nmid a$.
For \(j\ge0\), define the Dickson polynomials as follows: 
\begin{equation}\label{eq:P}
 P_0(X)=2,\qquad P_1(X)=X,\qquad
 P_{j+1}(X)=XP_j(X)-P_{j-1}(X)\quad(j\ge1).
\end{equation}
These are integer polynomials. One can verify that this recurrence gives exactly the sequence defined in \eqref{eq:PP}. 

For an odd integer \(N>1\), let
\[
 \calA_N=(\Z/N\Z)[t]/(t^2-3),\qquad
 \overline{a+bt}=a-bt.
\]
For an element \(a+bt\) in \(\calA_N\), define
\[
 \Tr(a+bt)=2a,\qquad \Nm(a+bt)=a^2-3b^2,
 \qquad G_N=\{w\in\calA_N:\Nm(w)=1\}.
\]
Equivalently, \(\Tr(w)=w+\bar w\) and \(\Nm(w)=w\bar w\).
Every element \(w\in G_N\) is a unit in \(\calA_N\) with inverse \(\bar w\), 
so \(G_N\) is a subgroup of $\calA_N^{\times}$. We write \(\varepsilon=2+t\) in $\calA_N$, so \(\varepsilon^{-1}=2-t\), \(\Nm(\varepsilon)=1\) and
\(\Tr(\varepsilon)=4\). When working in \(\Q(\sqrt3)\) or a quotient ring of $\calA_N$, $\varepsilon$ also denotes \(2+\sqrt3\) or the image of $2+t$.

\begin{lemma}\label[lemma]{lem:polynomials}
For every unit \(u\) in a commutative ring $R$ and each nonnegative integer $k$,
\begin{equation}\label{eq:trace-identity}
 P_k(u+u^{-1})=u^k+u^{-k}.
\end{equation}
For all nonnegative integers \(a,b\),
\begin{equation}\label{eq:composition}
 P_a(P_b(X))=P_{ab}(X).
\end{equation}
For every odd positive integer \(r\), there is a polynomial
\(H_r(X)\in\Z[X]\) such that
\begin{equation}\label{eq:odd-polynomial}
 P_r(X)=XH_r(X),\qquad H_r(0)=(-1)^{\frac{r-1}{2}}r.
\end{equation}
\end{lemma}
\begin{proof}
The sequence \(u^k+u^{-k}\) has the same initial values as \eqref{eq:P}. A direct computation using the recurrence shows that \eqref{eq:trace-identity} holds.
Next, work in the Laurent polynomial ring
\(\mathbb{Z}[U,U^{-1}]\). Applying
\eqref{eq:trace-identity} first to \(U\) and then to \(U^b\),
we obtain
$P_a(P_b(U+U^{-1}))=P_{ab}(U+U^{-1}).$
The substitution homomorphism
\[
  \mathbb{Z}[X]\longrightarrow\mathbb{Z}[U,U^{-1}],
  \qquad f(X)\longmapsto f(U+U^{-1}),
\]
is injective, which proves \eqref{eq:composition}. Induction using the defining recurrence gives
$P_k(-X)=(-1)^kP_k(X).$
Hence, for odd \(r\), \(P_r(0)=0\), so we can
write
$P_r(X)=XH_r(X)$ with $H_r(X)\in\mathbb{Z}[X]$. 
Evaluating the recurrence
at zero gives $P_{k+1}(0)=-P_{k-1}(0)$. 
Since \(P_0(0)=2\) and \(P_1(0)=0\), it follows that
$P_{2j}(0)=2(-1)^j$, $P_{2j+1}(0)=0$. 
Differentiating the recurrence and then evaluating at zero
yields $P_{k+1}'(0)=P_k(0)-P_{k-1}'(0)$. 
Starting with \(P_1'(0)=1\), induction now gives $P_{2j+1}'(0)=  (-1)^j(2j+1)$ for $j\ge1.$
Since \(P_r(X)=XH_r(X)\), we have \(H_r(0)=P_r'(0)\).
Writing \(r=2j+1\), we conclude that $H_r(0)=(-1)^{\frac{r-1}{2}}r$ 
as required.
\end{proof}

\begin{lemma}\label[lemma]{lem:nonzero-reduction}
Let \(N>1\), let \(p\) be an odd prime with \(p\nmid N\),
and let \(c\in\Z\). If
\[
 P_p(c)\equiv0\pmod N,\qquad c\not\equiv0\pmod N,
\]
then there is a prime divisor \(q\) of \(N\) such that
\(c\not\equiv0\pmod q\).
\end{lemma}
\begin{proof}
Suppose that every prime divisor $q$ of \(N\) divides \(c\).
By \cref{lem:polynomials}, \(P_p(c)=cH_p(c)\) and $H_p(c)\equiv H_p(0)=(-1)^{\frac{p-1}{2}}p\not\equiv0\pmod q$. Write \(q^e\parallel N\). Then \(q^e\mid cH_p(c)\), but $q\nmid H_p(c)$ implies \(q^e\mid c\). Hence \(N\mid c\), a contradiction.
\end{proof}

\begin{lemma}\label[lemma]{lem:frobenius}
Let \(N\) be an odd prime with \(\leg3N=-1\). Then
\(\calA_N\cong\FF_{N^2}\) and for all \(a,b\in\FF_N\),
\begin{equation}\label{eq:frobenius}
 (a+bt)^N=a-bt=\overline{a+bt}.
\end{equation}
In particular, \(\Nm(\xi)=\xi^{N+1}\) for every
\(\xi\in\calA_N\).
\end{lemma}
\begin{proof}
A negative Legendre symbol indicates that the polynomial \(T^2-3\) is irreducible over \(\FF_N\), 
so the resulting quotient ring is a field with \(N^2\) elements. Fermat's little theorem and Euler's criterion
give
\[
 (a+bt)^N=a+b\,t^N
 =a+b\,t\,3^{\frac{N-1}{2}}=a-bt.
\]
Multiplication by \(a+bt\) proves the assertion about the norm.
\end{proof}

\begin{lemma}\label[lemma]{lem:vanishing-trace}
Let \(N>1\) be odd, and let \(w=\frac{x+yt}{2}\in G_N\).
For every integer \(k\ge0\), the equation 
\begin{equation}\label{eq:w-trace}
 P_k(x)=\Tr(w^k)=w^k+w^{-k}
\end{equation}
holds in \(\mathcal A_N\).
Consequently, \(P_k(x)\equiv0\pmod N\) if and only if
\(w^{2k}=-1\) in \(\mathcal A_N\).
\end{lemma}
\begin{proof}
Since \(\Nm(w)=1\), we have \(\bar w=w^{-1}\) and
\(x=w+w^{-1}\). Equation \eqref{eq:w-trace} follows from
\cref{lem:polynomials} and the definition of the trace.
Multiplication by the unit \(w^k\) gives the desired equivalence. 
This argument is also valid for composite $N$.
\end{proof}

\begin{lemma}\label[lemma]{lem:local-group}
Let \(q\ne2,3\) be prime. Then \(G_q\) is a cyclic group of order $q-\leg3q$.
\end{lemma}
\begin{proof}
If \(\leg3q=1\), choose \(c\in\FF_q\) with \(c^2=3\).
One can check that the map
\[
 \calA_q\longrightarrow\FF_q\times\FF_q,
 \qquad a+bt\longmapsto(a+bc,a-bc)
\]
is a ring isomorphism. 
Thus \(G_q\) is isomorphic to the subgroup \(\{(u,u^{-1}):u\in\FF_q^\times\}\), which is 
a cyclic group of order \(q-1\).
If \(\leg3q=-1\), \cref{lem:frobenius} gives \(\calA_q\cong\FF_{q^2}\) and identifies the norm map with
\(w\mapsto w^{q+1}\). 
Its kernel $G_q$ is a cyclic subgroup 
of order \(q+1\) in the cyclic group \(\FF_{q^2}^\times\).
\end{proof}

\begin{lemma}\label[lemma]{lem:fixed-unit}
If \(q\equiv7\pmod{24}\) is prime, then in \(G_q\)
\begin{equation}\label{eq:fixed-half-power}
 \varepsilon^{\frac{q+1}{2}}=-1.
\end{equation}
Consequently \(v_2(\ord(\varepsilon))=v_2(q+1)\).
\end{lemma}
\begin{proof}
Quadratic reciprocity gives
\(\leg2q=1\) and \(\leg3q=-1\), hence \(\leg6q=-1\).
By \cref{lem:frobenius,lem:local-group}, \(\calA_q\cong\FF_{q^2}\), $|G_q|=q+1$
and conjugation is the \(q\)-th power map. Put \(\eta=3+t\).
Since
\(\Nm(\eta)=6\) and
\(\varepsilon=\frac{\eta}{\bar\eta}=\eta^{1-q}\), 
we obtain
\(
 \varepsilon^{\frac{q+1}{2}}
 =\eta^{-\frac{q^2-1}{2}}
 =6^{-\frac{q-1}{2}}
 =\leg6q=-1.
\)
The order of \(\varepsilon\) divides \(q+1\), but not
\(\frac{q+1}{2}\). Its two-adic valuation is therefore
\(v_2(q+1)\).
\end{proof}

\section{The main theorem}
\label{sec:criterion}
We now consider a broader class of integers that includes the original family for odd $p$. Assume that $p$ is an odd prime. Let
\begin{equation}\label{eq:input}
 N>1,\qquad L=N+1,\qquad 3\nmid L,\qquad s=v_2(L)\ge2,\qquad n=v_p(L)\ge1
\end{equation}
and put $F=2^sp^n,\ R=\frac{L}{F}.$ Thus $N=FR-1$ and \(\gcd(R,2p)=1\). Assume further that 
\begin{equation}\label{eq:parameters}
R<B(F), \ \ \ \text{where} \ 
 B(F)=\begin{cases}
 6F-1,&F\equiv1\pmod3\\
 6F-5,&F\equiv2\pmod3.
 \end{cases}
\end{equation} 

\begin{theorem}\label{thm:criterion}
Assume \eqref{eq:input} and \eqref{eq:parameters}.
Then \(N\) is prime if and only if there exist integers \(x,y\)
such that
\begin{equation}\label{eq:certificate}
 x^2-3y^2\equiv4\pmod N,\qquad
 P_{\frac{L}{4}}(x)\equiv0\pmod N,\qquad
 P_{\frac{L}{4p}}(x)\not\equiv0\pmod N.
\end{equation}
Equivalently, with all terms reduced modulo \(N\), define
\begin{equation}\label{eq:A}
 A_0=P_{2^{s-2}R}(x),\ \ \ 
 A_j=P_p(A_{j-1})\ \ \text{for} \ \ 1\le j\le n.
\end{equation}
The last two conditions in \eqref{eq:certificate} are
\(A_n=0\) and \(A_{n-1}\ne0\) in \(\Z/N\Z\).
\end{theorem}

\begin{proof}
First suppose that \(N\) is prime. The input conditions give
\(N\equiv3\pmod4\) and \(N\equiv1\pmod3\), hence
\(N\equiv7\pmod{12}\) by the Chinese remainder theorem. Quadratic reciprocity gives
\(
 \leg3N=-1.
\)
Consequently \(G_N\) is cyclic of order \(L\) by \cref{lem:local-group}. Choose a generator \(w=\frac{x+yt}{2}\). Its norm is one, which gives the first congruence. The elements
\(w^{\frac{L}{2}}\) and \(w^{\frac{L}{p}}\) have orders $2$ and 
\(p\), respectively. The unique element of order 2 in
\(G_N\) is \(-1\) because $\calA_N$ is a field. Hence
\(w^{\frac{L}{2}}=-1\). Moreover, $w^{\frac{L}{2p}}\ne-1$, since otherwise we would have $w^{\frac{L}{p}}=1$. \cref{lem:vanishing-trace} gives the last two congruence conditions. This proves necessity.

Conversely, suppose that \eqref{eq:certificate} holds and put
\(w=\frac{x+yt}{2}\). The first congruence in \eqref{eq:certificate} implies $w\in G_N$. By \cref{lem:vanishing-trace}, the element \(z=w^{\frac{L}{4}}\) has trace zero and satisfies
\begin{equation}\label{eq:half-power}
 z^2=-1,\qquad w^{\frac{L}{2}}=-1,\qquad w^L=1.
\end{equation}

First, we prove that every prime divisor of \(N\) is congruent to \(1\) modulo  \(3\). Indeed, \(\Tr(z)=0\) and the invertibility of \(2\) in $\calA_N$ show that \(z=ct\) for some \(c\in  \mathbb{Z}/N\mathbb{Z}\). Thus $3c^2\equiv-1\pmod N$.
In particular, \(3\nmid N\). If \(r\mid N\) is prime, then
\(r\ne2,3\). Set \(\eta=3c\). Then \(\eta^2=-3\) in
\(\FF_r\). The element \(\omega=\frac{-1+\eta}{2}\) satisfies
\(\omega^2+\omega+1=0\) and \(\omega\ne1\). Therefore $\omega$ 
has order 3 in \(\FF_r^\times\), proving $r\equiv1\pmod3$.
Every positive divisor of \(N\) is consequently congruent to
\(1\) modulo \(3\).

Next, we show that the order of the image of \(w\) modulo at
least one prime divisor of \(N\) is divisible by \(F\). Set
\(S=P_{\frac{L}{4p}}(x)\). By \cref{lem:polynomials},
\(P_p(S)\equiv0\pmod N\) and \(S\not\equiv0\pmod N\). 
Since \(p\mid N+1\), we have \(p\nmid N\), and
\cref{lem:nonzero-reduction} gives a prime divisor \(q\) of $N$ with \(S\not\equiv0\pmod q\). Obviously $q\ne2,p$.
Let \(d\) be the order of the image of \(w\) in \(G_q\).
Equation \eqref{eq:half-power} gives \(d\mid L\) and
\(d\nmid \frac{L}{2}\), so \(v_2(d)=v_2(L)=s\). If \(d\mid \frac{L}{p}\),
then \(w^{\frac{L}{p}}=1\) in \(G_q\), and
\(
 w^{\frac{L}{2p}}=w^{\frac{L}{2}}\bigl(w^{\frac{L}{p}}\bigr)^{-\frac{p-1}{2}}=-1.
\)
By \cref{lem:vanishing-trace}, this would give
\(S=P_{\frac{L}{4p}}(x)\equiv0\pmod q\), a contradiction.
Thus \(v_p(d)=n\), and \cref{lem:local-group} gives $F\mid d\mid q-\leg3q$.

Now suppose that \(N\) is composite and write \(M=\frac{N}{q}>1\).
If \(\chi=\leg3q\), then
\(q\equiv\chi\pmod F\) and
\(M\equiv-\chi\pmod F\), because \(N\equiv-1\pmod F\).
Consequently, there exist positive integers \(a,b\) such that 
\begin{equation}\label{eq:factorization}
 N=(aF-1)(bF+1),\qquad R=abF+a-b.
\end{equation}
Both factors in \eqref{eq:factorization} are congruent to \(1\)
modulo \(3\). Hence $aF\equiv2\pmod3$ and $3\mid b$. 
Moreover \(a,b\) have opposite parity because \(R\) is odd
and \(F\) is even. It can be verified directly that the function \(f(a,b)=abF+a-b\) is strictly increasing in each positive integer variable. 

If \(F\equiv1\pmod3\), then \(a\ge2\) and \(b\ge3\), so
\(
 R\ge f(2,3)=6F-1=B(F).
\)
If \(F\equiv2\pmod3\), then \(a\equiv1\pmod3\). 
For odd \(a\), the integer \(b\) is an even multiple of three,
giving \(R\ge f(1,6)=6F-5\). For even \(a\), we have
\(a\ge4\) and \(b\ge3\), giving
\(R\ge f(4,3)=12F+1>6F-5\). In either case \(R\ge B(F)\),
contrary to the hypothesis. Thus \(N\) is prime.

Finally, \eqref{eq:composition} gives
\(A_j=P_{2^{s-2}Rp^j}(x)\). In particular,
\(A_n=P_{\frac{L}{4}}(x)\) and \(A_{n-1}=P_{\frac{L}{4p}}(x)\), proving
the asserted recursive form.
\end{proof}

\cref{lem:vanishing-trace} shows that the vanishing of terms of the sequence modulo \(N\) is closely related to the order of a particular element of \(G_N\). This observation leads to the following equivalent formulation in terms of an element of a prescribed order in $G_N$.

\begin{theorem}\label{thm:order-criterion}
Assume \eqref{eq:input} and \eqref{eq:parameters}. 
The following statements are equivalent.
\begin{enumerate}[label=\textup{(\roman*)}]
\item \(N\) is prime.
\item There exists \(w\in G_N\) such that
\begin{equation}\label{eq:w-order-conditions}
 w^{\frac{L}{2}}=-1,\qquad w^{\frac{L}{p}}\ne1.
\end{equation}
\item There exists \(h\in G_N\) such that
\begin{equation}\label{eq:h-order-conditions}
 \ord(h)=F,\qquad h^{\frac{F}{2}}=-1.
\end{equation}
\end{enumerate}
\end{theorem}

\begin{proof}
We first show that (i) implies (ii). Suppose that \(N\) is
prime. As in the proof of \cref{thm:criterion},
the group \(G_N\) is cyclic of order \(L\). Choose a generator
\(w\) of \(G_N\). Then \(w^{\frac{L}{2}}\) has order two and hence
equals \(-1\), the unique element of order two in \(G_N\).
Moreover, \(w^{\frac{L}{p}}\) has order \(p\), so it is not equal to
one. Thus (ii) holds.

We now assume (ii) and prove (i). Write \(w=\frac{x+yt}{2}\), where \(x,y\) are
integers representing the corresponding residue classes.
Since \(w\in G_N\), we have
\[
  \frac{x^2-3y^2}{4}\equiv1\pmod N,\ \ \ 
  x^2-3y^2\equiv4\pmod N.
\]
The equality \(w^{\frac{L}{2}}=-1\), together with
\cref{lem:vanishing-trace}, gives
\(
  P_{\frac{L}{4}}(x)\equiv0\pmod N.
\)
If \(P_{\frac{L}{4p}}(x)\equiv0\pmod N\), the same lemma would give
\(w^{\frac{L}{2p}}=-1\). Squaring this equality would yield
\(w^{\frac{L}{p}}=1\), contrary to (ii). Therefore,
\(
  P_{\frac{L}{4p}}(x)\not\equiv0\pmod N.
\)
All the conditions of \cref{thm:criterion} are satisfied,
so \(N\) is prime. This proves (i).

To prove that (ii) implies (iii), set \(h=w^R\). Then $h\in G_N$ because $w\in G_N$. Since
\(L=FR\), we obtain
\[
  h^{\frac{F}{2}}=w^{\frac{L}{2}}=-1,\qquad
  h^F=w^L=1,\qquad
  h^{\frac{F}{p}}=w^{\frac{L}{p}}\ne1.
\]
Let \(d=\operatorname{ord}(h)\). The equality \(h^F=1\)
shows that \(d\mid F\). On the other hand, \(d\) does not divide  \(\frac{F}{2}\) or \(\frac{F}{p}\). Since \(F=2^sp^n\), these
conditions force
\[
  v_2(d)=s,\qquad v_p(d)=n.
\]
Consequently, \(d=F\), proving (iii).

Finally, assume (iii) and set \(w=h\). Since \(R\) is odd,
\(
  w^{\frac{L}{2}}=\bigl(h^{\frac{F}{2}}\bigr)^R=-1.
\)
The element \(h^{\frac{F}{p}}\) has order \(p\) and 
\(\gcd(R,p)=1\), so 
\[
\text{ord}(h^{\frac{L}{p}})=\text{ord}((h^{\frac{F}{p}})^R)=\frac{\text{ord}(h^{\frac{F}{p}})}{\gcd(R,p)}=p.
\]
Thus
\(
  w^{\frac{L}{p}}=\bigl(h^{\frac{F}{p}}\bigr)^R\ne1.
\)
This establishes (ii) and completes the proof.
\end{proof}

\begin{remark}\label[remark]{rem:half-power}
The equality \(h^{\frac{F}{2}}=-1\) in \cref{thm:order-criterion} (iii) cannot be omitted when we do not know whether $N$ is prime. For composite $N$, an element $h\in G_N$ of order $F$ may satisfy $h^{F/2}\ne-1$. For example, take
\[
 N=1539=19\cdot81,\qquad p=5,\qquad F=20,\qquad R=77.
\]
Here \(N+1=FR\), \(3\nmid N+1\), and
\(R=77<B(20)=115\), so the hypotheses hold. The Chinese
remainder theorem gives \(G_N\cong G_{19}\times G_{81}\).
If \(g\) generates the cyclic group \(G_{19}\) of order
\(20\), the element corresponding to \((g,1)\) has order
\(F\), but its \(\frac{F}{2}\)-th power is \((-1,1)\), rather
than \((-1,-1)\).
\end{remark}

\begin{remark}\label[remark]{rem:2}
The case \(n=0\) has a simpler criterion. 
Let \(N>3\), and write
\(
  L=N+1=FR,\ F=2^s,\ s\ge2,
\)
where \(R\) is odd. Assume that \(3\nmid L\) and \(R<B(F)\).
Then \(N\) is prime if and only if there exist integers \(x,y\)
such that
\[
  x^2-3y^2\equiv4\pmod N,
  \qquad
  P_{\frac{L}{4}}(x)\equiv0\pmod N.
\]
No condition on a preceding term is required.

Indeed, put \(w=\frac{x+yt}{2}\in G_N\). The terminal congruence 
is equivalent to \(w^{\frac{L}{2}}=-1\). For every prime divisor \(q\)
of \(N\), the image \(w_q\) of \(w\) in \(G_q\) therefore
satisfies
\(
  v_2(\text{ord}(w_q))=s.
\)
Consequently, the full factor \(F=2^s\) divides every such
order. The remaining argument is the same as in the proof of \cref{thm:criterion}. The congruence condition forces every
prime divisor of \(N\) to be congruent to \(1\) modulo \(3\),
and compositeness would imply \(R\ge B(F)\), a contradiction.
Conversely, if \(N\) is prime, then \(G_N\) is cyclic of order
\(L\), and a generator gives the required congruences.
\end{remark}

\section{The original question}
\label{sec:original}
Let $L=N+1=8kp^n$ as in \eqref{eq:original-input}. Define $S_0(x)=P_{2kp^2}(x)$ and $S_i(x)=P_p(S_{i-1}(x))$ for $i\ge 1$, so that $S_i=S_i(4)$. For odd $p$, put $s=3+v_2(k)$, $m=n+v_p(k)$, $F=2^s p^m$, and $R=L/F$. We apply \cref{thm:criterion} with $m$ in place of $n$. For $p=2$, take $F=2^{n+3+v_2(k)}$ and $R=\frac{L}{F}$, and apply Remark 10. In either case, $R\mid k$ and $64k^2<L=FR$, so $R<\frac{F}{64}<B(F)$. Also, $3\nmid L$. By (2.3), the last two terms of the recurrence with parameter $x$ satisfy
\[
 S_{n-2}(x)=P_{\frac{L}{4}}(x),\qquad S_{n-3}(x)=P_{\frac{L}{4p}}(x).
\]

\subsection{The forward implication and two converses}

\begin{corollary}\label{thm:original}
Let \(N\) satisfy \eqref{eq:original-input} and let $S_i$ satisfy \eqref{eq:se}. Then the following assertions hold.
\begin{enumerate}[label=\textup{(\roman*)}]
\item If \(N\) is prime, then \(S_{n-2}\equiv0\pmod N\).
\item If \(p=2\), then $N$ is prime if and only if 
\(S_{n-2}\equiv0\pmod N\).
\item If \(p\) is odd, then
\(S_{n-2}\equiv0\pmod N\) and \(S_{n-3}\not\equiv0\pmod N\) imply \(N\) is prime.
\item Suppose that \(p\) is odd. Then $N$ is prime if and only if there exist integers $x$, $y$ such that 
\[
 x^2-3y^2\equiv4\pmod N,\qquad
 S_{n-2}(x)\equiv0\pmod N,\qquad
 S_{n-3}(x)\not\equiv0\pmod N.
\]
\end{enumerate}
\end{corollary}
\begin{proof}
For (i), suppose that \(N\) is prime. It is greater than
three, and the hypotheses give \(N\equiv7\pmod8\) and
\(3\nmid N+1\). Thus \(N\equiv1\pmod3\), so
\(N\equiv7\pmod{24}\). Apply \cref{lem:fixed-unit} and
\cref{lem:vanishing-trace}. Part (i) gives the forward implication in (ii). For the converse, apply \cref{rem:2} with $(x,y)=(4,2)$. 
For (iii), take $x=4$, $y=2$ and use \cref{thm:criterion}. (iv) is a corollary of \cref{thm:criterion}.
\end{proof}

\begin{remark}\label[remark]{rem:not necessary}
The extra condition in (iii) is not necessary for primality. For example, when $(p,n,k)=(5,3,14)$, the integer $N=13999$ is prime, but $S_0\equiv S_1\equiv0\pmod N$. This illustrates the role of the variable parameter $x$ in (iv).
\end{remark}

\subsection{A counterexample to the sufficiency claim in the original problem}
\label{sec:counterexample}
In this section, we analyze why the congruence \(S_{n-2}\equiv0\pmod N\) in the original problem does not imply that $N$ is prime and give a composite counterexample.

The terminal congruence gives
\(\varepsilon^{\frac{L}{2}}=-1\). Consequently, at every prime
divisor \(q\) of \(N\), the order \(d\) of
\(\varepsilon\) in \(G_q\) satisfies
\(
 d\mid L\ \text{and}\ v_2(d)=v_2(L).
\)
For odd \(p\), these conditions do not force
\(v_p(d)=v_p(L)\); the order may even be relatively prime
to \(p\). Indeed, raising \(-1\) to an odd power preserves
\(-1\). Equivalently, \(P_p(0)=0\), so once a term of the
recurrence vanishes, all subsequent terms vanish. The
inequality \(8k<p^n\) excludes a composite in the proof of
\cref{thm:original}\textup{(iii)} only after a factor \(p^n\)
has been shown to divide the order of $\varepsilon$ in some $G_q$.

This observation suggests constructing a composite for which
\(\varepsilon\) has order dividing $D$, with $p\nmid D$. Consider $$N=qr,\ \text{where}\ q=D-1,\ r=aD+1.$$ 
If \(D\equiv8\pmod{24}\), \(6\mid a\), and both factors
are prime, then \(q\equiv7\pmod{24}\) and
\(r\equiv1\pmod{24}\). $G_q$ and $G_r$ consequently
have orders \(D\) and \(aD\). The order of \(\varepsilon\) in \(G_q\) divides \(D\).
We seek parameters for which its order in \(G_r\) also
divides \(D\). Moreover,
\(\varepsilon^{\frac{D}{2}}=-1\) modulo \(q\) follows from
\cref{lem:fixed-unit}; the same equality modulo \(r\) needs to be checked additionally. 
Since $N+1=(D-1)(aD+1)+1=D(aD-a+1)$, we can arrange for $p^3\mid N+1$ while keeping $p\nmid D$ by imposing
\begin{equation}\label{eq:counter-parameters}
 aD-a+1=cp^3,\qquad 8k=cD,
\end{equation}
where \(c\) is odd and \(p\nmid D\). If the factors are
coprime and \(\varepsilon^{\frac{D}{2}}=-1\) in $G_q$ and $G_r$, the
Chinese remainder theorem gives \(\varepsilon^{\frac{D}{2}}=-1\) in $G_N$. Since \(4k=\frac{cD}{2}\), it follows that
\(
 \varepsilon^{4kp^j}=-1\ \text{for}\ j\ge0,
\)
and hence all the required terminal congruences hold. The
inequality \(8k<p^3\) becomes $(a-c^2)D>a-1$, so $c^2<a$. For each pair $(a,p)$, the congruence $cp^3\equiv1\pmod a$ therefore determines at most one admissible $c$. By searching for $D,a$ and $c$ satisfying these relations, we find the following counterexample. 
Taking 
\[
 D=89174309391704,\qquad a=750,\qquad c=23,
\]
we obtain a composite $N$ satisfying \(S_{n-2}\equiv0\pmod N\), where
\[
 p=142733,\qquad n=3,\qquad k=256376139501149,
 \]
 \[
 N=8kp^3-1=5964043091615444372320283325703=89174309391703\times66880732043778001.
\]
In this example the order of \(\varepsilon\) modulo \(N\)
divides \(D\), and \(p\nmid D\). The terminal congruence
therefore holds without any factor \(p\) in that order.
The preceding term condition detects precisely this defect.

Using this construction, we extended our search over the range $a \le 1000$, $c \le 100$, and $D \le 10^{17}$, finding four counterexamples in total, including the example already exhibited. See Table~\ref{tab:counterexamples-acd}.

\begin{table}[htbp]
  \centering
  \small
  \setlength{\tabcolsep}{3pt}
  \renewcommand{\arraystretch}{1.15}
  \begin{tabular}{@{}rrrrcr@{}}
    \toprule
    $a$ & $c$ & $D$ & $p$ & $n$ & $N$ \\
    \midrule
    750 & 23 & 89174309391704 & 142733 & 3 &
    5964043091615444372320283325703 \\
    60 & 7 & 12629128001325968 & 476587 & 3 &
    9569692444432537606495419389989327 \\
    48 & 5 & 42124132387339184 & 739493 & 3 &
    85173241410531741118160311960779439 \\
    66 & 5 & 62690969533436600 & 938843 & 3 &
    259390405628790211442323790817580999 \\
    \bottomrule
  \end{tabular}
    \caption{Counterexamples found in the range $a \le 1000$, $c \le 100$, and $D \le 10^{17}$.}
  \label{tab:counterexamples-acd}
\end{table}

We also conducted an exhaustive search in three smaller search spaces. No counterexamples were found in these searches. See Section~\ref{subsec:counterexample-search} for details.

\section{Two algorithms for primality testing}
\label{sec:arithmetic}

For prime inputs \(N\), the group \(G_N\) is cyclic of order
\(FR\). \cref{thm:order-criterion} implies that it suffices to construct a generator of its subgroup of order \(F\). The construction does not require a factorization of the cofactor $R$. In this section we give a randomized construction and a deterministic construction under ERH, yielding two algorithms for primality testing.

We present some preliminaries for the two algorithms.

\begin{lemma}\label[lemma]{lem:parametrization}
Let \(N\) be odd, and suppose that
\(d=a^2-3b^2\) is relatively prime to \(N\). Then
\begin{equation}\label{eq:parametrization}
 w=\frac{a+bt}{a-bt}
   =(a^2+3b^2+2ab\,t)d^{-1}\in G_N.
\end{equation}
In particular, the residues
\begin{equation}\label{eq:xy}
 x=2(a^2+3b^2)d^{-1},\qquad y=4ab\,d^{-1}
\end{equation}
satisfy \(x^2-3y^2\equiv4 \pmod N\).
\end{lemma}
\begin{proof}
Writing \(\xi=a+bt\), we have \(\xi\bar\xi=d\), so both
\(\xi\) and \(\bar\xi\) are units. Their quotient has norm
one. Expanding \(\frac{\xi^2}{d}\) gives \eqref{eq:parametrization}
and \eqref{eq:xy}.
\end{proof}

Represent \(a+bt\) by \((a,b)\). Multiplication in \(\calA_N\)
is given by
\begin{equation}\label{eq:multiplication}
 (a,b)(c,d)=(ac+3bd,\,ad+bc)\pmod N.
\end{equation}
This computation uses three modular multiplications, since 
\(ad+bc=(a+b)(c+d)-ac-bd\). Every power below is evaluated
by binary exponentiation using \eqref{eq:multiplication}.

Given a proposed certificate \((x,y)\), the verifier first
checks \(x^2-3y^2\equiv4\pmod N\). If the congruence holds, let 
\(w=\frac{x+yt}{2}\) and compute
\begin{equation}\label{eq:verify-powers}
 z=w^{\frac{L}{4p}}=z_0+z_1t,\qquad
 z^p=v_0+v_1t.
\end{equation}
By \cref{lem:vanishing-trace},
\begin{equation}\label{eq:verify-traces}
 P_{\frac{L}{4}}(x)=2v_0,\qquad P_{\frac{L}{4p}}(x)=2z_0.
\end{equation}
Define \(\Verify(N,p,x,y)\) to accept when \(x^2-3y^2\equiv4\pmod N\) holds and both \(v_0=0\) and \(z_0\ne0\) hold in \(\mathbb{Z}/N\mathbb{Z}\). Since $2$ is invertible, \(\Verify(N,p,x,y)\) accepts if and only if \eqref{eq:certificate} holds.

For complexity estimates, let $\ell=\lceil\log_2 N\rceil$. 
All complexity bounds below count bit operations.
By the multiplication algorithm of Harvey and van der Hoeven
\cite{HvH}, two integers of \(O(\ell)\) bits can be multiplied
in \(O(\ell\log\ell)\) bit operations. Fast division and
modular reduction have the same asymptotic cost
\cite[Sections~1.4.4 and~2.4]{BZ}. A greatest common divisor
can be computed in \(O(\ell(\log\ell)^2)\) bit operations
using a fast gcd algorithm; the same bound applies to
computing a modular inverse, when it exists, using a fast
extended gcd algorithm \cite[Sections~1.6.3 and~2.5]{BZ}. 
Consequently, one multiplication in \(\mathcal A_N\) costs
\(O(\ell\log\ell)\) bit operations, and binary exponentiation
with an exponent of \(O(\ell)\) bits costs
\(O(\ell^2\log\ell)\) bit operations.
The two exponents in \eqref{eq:verify-powers} satisfy
\(
  \log(\frac{L}{4p})+\log p
  =\log(\frac{L}{4})
  =O(\ell).
\) 
Their evaluation therefore requires \(O(\ell)\)
multiplications in \(\mathcal A_N\). Including the norm
check and the remaining arithmetic, certificate verification
costs \(O(\ell^2\log\ell)\) bit operations.

Next we present the two algorithms. For both algorithms, an \emph{admissible input} is an integer \(N\) satisfying
\eqref{eq:input} and \eqref{eq:parameters}.
Both algorithms assume that $p$ is known in advance to be prime. They first test whether \(3\mid N\). If so, \(3\) is a proper factor since \(N\ge19\).

\subsection{A randomized algorithm}
\label{sec:randomized}

The first algorithm samples the parameters in
\cref{lem:parametrization} at random and directly tests whether $v_0=0$ and $z_0\ne0$.
The algorithm also computes $\gcd(z_0,N)$, which may produce a nontrivial factor when $N$ is composite.

Algorithm~\ref{alg:random} describes a single randomized trial after the preliminary check for divisibility by $3$. If the algorithm returns \(\Inconclusive\), one can repeat the trial with independent random choices.

\begin{algorithm}[H]
\small
\caption{The randomized algorithm}
\label{alg:random}
\begin{algorithmic}[1]
\Require An admissible input \(N,p\), with \(L=N+1\).
\Ensure \(\Prime\) with a certificate, \(\Composite\) with a certificate or \(\Inconclusive\).
\State Choose \((a,b)\) uniformly at random from
       \((\Z/N\Z)^2\setminus\{(0,0)\}\).
\State \(d\gets a^2-3b^2\bmod N\), \(g\gets\gcd(d,N)\).
\If{\(1<g<N\)}
  \State \Return \(\Composite\), with the factor \(g\).
\EndIf
\If{\(g=N\)}
  \State \Return \(\Composite\), with the nonzero pair \((a,b)\) of norm zero.
\EndIf
\State \(w\gets(a^2+3b^2+2ab\,t)d^{-1}\) in \(\calA_N\).
\State Compute \(z=w^{\frac{L}{4p}}=z_0+z_1t\).
\State \(g_z\gets\gcd(z_0,N)\).
\If{\(1<g_z<N\)}
  \State \Return \(\Composite\), with the factor \(g_z\).
\EndIf
\If{\(g_z=N\)}
  \State \Return \(\Inconclusive\).
\EndIf
\State Compute \(z^p=v_0+v_1t\).
\If{\(v_0=0\)}
  \State Write \(w=c+et\) and set \((x,y)\gets(2c,2e)\bmod N\).
  \State \Return \(\Prime\), with the certificate \((x,y)\).
\EndIf
\State \(g_v\gets\gcd(v_0,N)\).
\If{\(1<g_v<N\)}
  \State \Return \(\Composite\), with the factor \(g_v\).
\EndIf
\State \Return \(\Inconclusive\).
\end{algorithmic}
\end{algorithm}

\begin{proposition}\label[proposition]{prop:random-soundness}
Every \(\Prime\) or \(\Composite\) output of
\cref{alg:random} is correct. An output of
\(\Inconclusive\) makes no assertion about primality.
\end{proposition}
\begin{proof}
Every proper factor returned proves compositeness. If the
algorithm returns \(\Composite\) because \(g=N\), then
\((a,b)\ne(0,0)\) modulo \(N\), but
\(a^2-3b^2\equiv0\pmod N\). If \(N\) were prime, the input
conditions would give \(\leg3N=-1\). By \cref{lem:frobenius},
\(a+bt\) would be a nonzero element of \(\FF_{N^2}\),
whose norm \((a+bt)^{N+1}\) cannot be zero. This contradiction
proves compositeness in this branch.

If \(\Prime\) is returned,
\cref{lem:parametrization} gives the norm congruence, while
\eqref{eq:verify-traces} gives $P_{\frac{L}{4}}(x)\equiv0 \pmod N$  and $P_{\frac{L}{4p}}(x)\not\equiv0\pmod N$. Then $N$ is prime by \cref{thm:criterion}.

The output is inconclusive if the algorithm reaches line 16 with $z_0=0$ or line 27 with $v_0\ne0$. This output makes no assertion about primality. Table~\ref{tab:exp1-results} records inconclusive outcomes for both prime and composite inputs.
\end{proof}

\begin{theorem}\label{thm:random-probability}
For an admissible prime input, a single trial of
\cref{alg:random} returns a primality certificate with probability
$\frac{p-1}{2p}$. The probability that none of the \(j\) trials succeeds is \((\frac{p+1}{2p})^j\).
\end{theorem}
\begin{proof}
Assume that \(N\) is prime. The hypotheses imply that \(3\)
is a quadratic nonresidue modulo \(N\). Thus
\(\mathcal A_N\cong\mathbb F_{N^2}\), and for $\xi\in\mathbb F_{N^2}$, \cref{lem:frobenius} gives
\(
  \bar\xi=\xi^N.
\)
Choosing \((a,b)\) uniformly at random from
\(
  (\mathbb Z/N\mathbb Z)^2\setminus\{(0,0)\}
\)
therefore gives a uniformly distributed nonzero element
\(\xi=a+bt\) of \(\mathbb F_{N^2}\).
Its norm \(\xi^{N+1}\) is nonzero, so the algorithm constructs
\(
  w=\frac{\xi}{\bar\xi}=\xi^{1-N}.
\)

Consider the homomorphism
\[
  \psi:\mathbb F_{N^2}^{\times}\longrightarrow G_N,
  \qquad
  \psi(\xi)=\frac{\xi}{\bar\xi}=\xi^{1-N}.
\]
This map takes values in \(G_N\), and its kernel is
\[
  \ker\psi
  =\{\xi\in\mathbb F_{N^2}^{\times}:\xi^{N-1}=1\}
  =\mathbb F_N^{\times}.
\]
Consequently,
\[
  |\operatorname{im}\psi|
  =\frac{N^2-1}{N-1}
  =N+1
  =|G_N|,
\]
so \(\psi\) is surjective.
For any \(w\in G_N\), if \(\psi(\xi_0)=w\), then its full
preimage is the coset \(\xi_0\ker\psi\), which contains
exactly \(N-1\) elements.
It follows that each \(w\in G_N\) is obtained with probability
\(
  \frac{N-1}{N^2-1}=\frac1L.
\)

\cref{thm:order-criterion} implies that a trial succeeds precisely when
\(
  w^{\frac{L}{2}}=-1\ \text{and}\ w^{\frac{L}{p}}\ne1.
\) 
Let \(d=\operatorname{ord}(w)\). Since \(G_N\) is cyclic
of order \(L=2^sp^nR\), we have \(d\mid L\).
If \(v_2(d)<s\), then \(d\mid \frac{L}{2}\), giving \(w^{\frac{L}{2}}=1\).
If \(v_2(d)=s\), then \(w^{\frac{L}{2}}\ne1\), while
\((w^{\frac{L}{2}})^2=1\). Thus \(w^{L/2}=-1\). Similarly, \(v_p(d)<n\) gives \(d\mid \frac{L}{p}\) and hence
\(w^{\frac{L}{p}}=1\), whereas \(v_p(d)=n\) gives
\(w^{\frac{L}{p}}\ne1\).
Consequently, a trial succeeds precisely when
\[
  v_2(d)=s,\qquad v_p(d)=n.
\]
Choose a generator \(g\) of \(G_N\). We can then write
\(w=g^l\) uniquely, where \(1\le l\le L\).
Then we have 
\(
  d=\frac{L}{\gcd(l,L)}.
\) 
Since \(s=v_2(L)\) and \(n=v_p(L)\), the equality
\(v_2(d)=s\) holds precisely when \(2\nmid l\), and
\(v_p(d)=n\) holds precisely when \(p\nmid l\).
Thus a trial succeeds precisely for those exponents \(l\)
satisfying \(\gcd(l,2p)=1\).

Each element \(w\in G_N\) occurs with probability \(\frac{1}{L}\),
so \(l\) is uniformly distributed on \(\{1,\ldots,L\}\).
Because \(2p\mid L\), each residue class modulo \(2p\)
occurs exactly \(\frac{L}{2p}\) times in this interval.
There are \(\varphi(2p)=p-1\) residue classes relatively
prime to \(2p\). Therefore, the probability is
\(\frac{(\frac{L}{2p})\varphi(2p)}{L}=\frac{p-1}{2p}.\)
Finally, the probability that \(j\) independent trials
return no primality certificate is
\(
  (1-\frac{p-1}{2p})^j
  =\left(\frac{p+1}{2p}\right)^j.
\)
\end{proof}

\begin{theorem}\label{thm:random-complexity}
For an admissible input, the bit complexity of a single trial of \cref{alg:random}
is \(O(\ell^2\log\ell)\).
\end{theorem}
\begin{proof}
The principal computations are the two powers $z=w^{\frac{L}{4p}}$ and $z^p$. As established above, their evaluation by binary exponentiation requires \(O(\ell)\) multiplications in \(\mathcal A_N\). Using the multiplication bound of Harvey and van der Hoeven
\cite{HvH}, each such multiplication costs
\(O(\ell\log\ell)\) bit operations. The total cost of the
two exponentiations is therefore \(O(\ell^2\log\ell)\).

The remaining computations include evaluating
\(
  \gcd(d,N),\ \gcd(z_0,N),\ \gcd(v_0,N)
  \ \text{and}\ d=a^2-3b^2\bmod N.
\) When \(\gcd(d,N)=1\), the construction of \(w\) also requires
the modular inverse \(d^{-1}\bmod N\).
Thus a trial performs at most three gcd computations and
one modular inversion. Computing \(d\), constructing \(w\),
and forming the certificate require only a constant number
of additional modular additions and multiplications. 
By the bounds in \cite[Sections~1.6.3 and~2.5]{BZ}, these remaining operations have total cost \(O(\ell(\log\ell)^2)\).
This cost is absorbed into the \(O(\ell^2\log\ell)\) bound for the exponentiations. Early termination will reduce the number of operations.
Hence the arithmetic cost of one trial is
\(O(\ell^2\log\ell)\) bit operations.
\end{proof}

\subsection{A deterministic algorithm under ERH}
\label{sec:deterministic}

By \cref{thm:order-criterion}, a deterministic search for
a primality certificate can be reduced to constructing an
element \(w\in G_N\) of order \(F\) with
\(w^{\frac{F}{2}}=-1\). When $N$ is prime, $\ord(w)=F$ implies $w^{\frac{F}{2}}=-1$. We obtain the required element $w$ by constructing two elements of orders \(2^s\) and \(p^n\), respectively. 

Throughout this section, ERH denotes the Extended Riemann
Hypothesis for the Hecke \(L\)-functions used in the ray class
group bound\footnote{It suffices to assume that, for every number field $M$, all
nontrivial zeros of its Dedekind zeta function $\zeta_M(s)$ have real
part $\frac{1}{2}$. By Artin factorization, the Dedekind zeta function of a
ray class field is the product of the primitive Hecke $L$-functions
attached to the corresponding ray class characters. Each factor is holomorphic for $0<\operatorname{Re}(s)<1$.}. It guarantees that a suitable
\(p\)-th power nonresidue can be found in polynomial time on
prime inputs. 

First, we construct an element whose order has 2-adic valuation exactly \(s\). After excluding \(3\mid N\), every admissible input satisfies
\(N\equiv7\pmod{12}\). Define
\begin{equation}\label{eq:alpha}
 \alpha=\begin{cases}
 \delta t,\quad \delta\equiv3^{\frac{N-3}{4}}\pmod N,&s=2,\\
 2+t,&s\ge3.
 \end{cases}
\end{equation}
For \(s=2\), first check 
\begin{equation}\label{eq:delta}
 3\delta^2\equiv-1\pmod N.
\end{equation}

\begin{lemma}\label[lemma]{lem:alpha}
Let $N$ be an admissible input with $3\nmid N$. If $s=2$ and 
\eqref{eq:delta} fails, then $N$ is composite. 
In all other cases, the element $\alpha$ in \eqref{eq:alpha} has norm one. 
If \(N\) is prime, then
\begin{equation}\label{eq:alpha-order}
 \alpha^{\frac{L}{2}}=-1,\qquad v_2(\ord(\alpha))=s.
\end{equation}
\end{lemma}
\begin{proof}
For \(s=2\), Euler's criterion gives, on prime inputs,
\(3\delta^2=3^{\frac{N-1}{2}}=\leg3N=-1\). Hence failure of
the check excludes primality. Whenever the check holds,
\(\Nm(\delta t)=-3\delta^2=1\) and \((\delta t)^2=-1\).
For a prime input, this gives $\ord(\alpha)=$ $\ord(\delta t)=4$. Since \(\frac{L}{4}\) is odd, \(\alpha^{\frac{L}{2}}=(\alpha^{2})^{\frac{L}{4}}=-1\).

For \(s\ge3\), we have \(\alpha=\varepsilon=2+t\),
whose norm is one for every modulus. A prime input satisfies
\(N\equiv7\pmod{24}\), so both assertions in
\eqref{eq:alpha-order} follow from \cref{lem:fixed-unit}.
\end{proof}

Next we construct an element in $G_N$ whose order has $p$-adic valuation exactly \(n\). We will see that, when $N$ is prime, this is equivalent to constructing a $p$-th power nonresidue in $\mathbb F_{N^2}$. 

Let \(K=\Q(\sqrt3)\). For ideals in its ring of integers,
write \(\mathrm N\mathfrak a\) for the absolute ideal norm. The following lemma records some standard facts about the field $K$.

\begin{lemma}\label[lemma]{lem:number-field}
The ring of integers of \(K\) is \(\calO_K=\Z[\sqrt3]\),
its discriminant is \(12\), its class number is one, and
\[
 \calO_K^\times=\{\pm\varepsilon^j:j\in\Z\},
 \qquad \varepsilon=2+\sqrt3.
\]
\end{lemma}

To state the ray class group bound, we first recall the following notation for an arbitrary number field $K$. Readers may refer, for example, to \cite[Chapter 5]{milneCFT}. Let $M_K$ be the set of places of $K$. A \emph{modulus} of $K$ is a
function $\mathfrak m\colon M_K\to\mathbb Z_{\ge 0}$ of finite support
such that $\mathfrak m(v)\in\{0,1\}$ at each real place $v$ and
$\mathfrak m(v)=0$ at each complex place $v$. We write 
\(
  \mathfrak m=\mathfrak m_0\mathfrak m_\infty,\ 
  \mathfrak m_0=\prod_{\mathfrak p\ \mathrm{finite}}
      \mathfrak p^{\mathfrak m(\mathfrak p)},\ 
  \mathfrak m_\infty=\prod_{\substack{v\ \mathrm{real}\\
      \mathfrak m(v)=1}} v,
\)
where $\mathfrak m_0$ is an integral ideal of $\mathcal O_K$ and
$\mathfrak m_\infty$ is a formal product of real places. We write $|\mathfrak m_\infty|$ for the number of real places
occurring in this product.
For $\alpha\in K^\times$, we write $\alpha\equiv1\pmod{\mathfrak m}$
if
$\operatorname{ord}_{\mathfrak p}(\alpha-1)
    \ge \mathfrak m(\mathfrak p)$ for every $\mathfrak p\mid\mathfrak m_0$ and $v(\alpha)>0$ for every $v\mid\mathfrak m_\infty$, 
where each real place $v$ is identified with its embedding
$K\hookrightarrow\mathbb R$. Write $P_{\mathfrak{m},1}=\{(\alpha):\alpha\in K^\times,\ \alpha\equiv1\pmod{\mathfrak m}\}$. The ray class group modulo $\mathfrak m$ is 
\[
  \mathrm{Cl}_{\mathfrak m}(K)
  := I(\mathfrak m_0)\big/ P_{\mathfrak{m},1},
\]
where $I(\mathfrak m_0)$ is the group of fractional ideals coprime to
$\mathfrak m_0$. 

We use the following result to bound the norms of prime ideals whose classes generate \(\Cl_{\mathfrak m}(K)\).

\begin{result}[ERH] \cite[Theorem 1.2]{Wes}
Let $K$ be any number field, and $\Delta$ the absolute value of the
discriminant of $K$. Let $\mathfrak{m}$ be a modulus of $K$, with
finite part $\mathfrak{m}_0$ and infinite part $\mathfrak{m}_\infty$.
Let $\mathfrak h$ be a nonzero integral ideal of $\calO_K$. Let $H$ be a non-trivial
subgroup of the ray class group $\operatorname{Cl}_{\mathfrak{m}}(K)$.
Then $H$ is generated by the classes of the prime ideals in
\[
\left\{
\mathfrak{p} \text{ prime ideal in } K
\;\middle|\;
(\mathfrak{p},\mathfrak{h}\mathfrak{m}_0)=1,\,
[\mathfrak{p}]_{\mathfrak{m}}\in H,\,
\deg(\mathfrak{p})=1
\text{ and } \mathrm{N}(\mathfrak{p})<B
\right\},
\]
where
\[
B=
\left(
[\operatorname{Cl}_{\mathfrak{m}}(K):H]
\left(
2.71\log\bigl(\Delta \cdot \mathrm{N}(\mathfrak{h}\mathfrak{m}_0)\bigr)
+1.29\lvert\mathfrak{m}_\infty\rvert
+1.38\omega(\mathfrak{h}\mathfrak{m}_0)
\right)
+4.13
\right)^2,
\]
$[\mathfrak{p}]_{\mathfrak{m}}$ denotes the class of
$\mathfrak{p}$ in $\operatorname{Cl}_{\mathfrak{m}}(K)$,
and $\omega(\mathfrak{a})$ denotes the number of distinct
prime ideals dividing a nonzero integral ideal $\mathfrak{a}$.
\end{result}

\begin{lemma}\label[lemma]{lem:ray-bound}
Assume ERH. Let \(N\) be an admissible prime input and let $K=\mathbb{Q}(\sqrt{3})$. For
\(\mathfrak f=N\calO_K\), the ray class group \(\Cl_{\mathfrak f}(K)\) is generated
by the classes of prime ideals \(\mathfrak q\nmid\mathfrak f\)
with
\begin{equation}\label{eq:kappa}
 \mathrm N\mathfrak q\le\kappa_N,
 \qquad \kappa_N=18\bigl(\log(144N^2)\bigr)^2.
\end{equation}
\end{lemma}
\begin{proof}
The prime \(N\) is inert in \(K\), because \(\leg3N=-1\).
Thus \(\mathfrak f\) is a prime ideal of norm \(N^2\).
If \(\Cl_{\mathfrak f}(K)\) is nontrivial, take \(\mathfrak{m}=\mathfrak{f}\), \( \mathfrak{h}=\calO_K\) and \(H=\Cl_{\mathfrak f}(K)\) in the above result. Thus \(\mathfrak{m}_{0}=N \mathcal{O}_{K}\), \(\omega(\mathfrak{m}_{0})=1\), \(\Delta=12\) and $\lvert\mathfrak{m}_\infty\rvert=0$, so the required prime ideal norms are bounded by
\[
 \bigl(2.71\log(12N^2)+1.38+4.13\bigr)^2
 <18\bigl(\log(144N^2)\bigr)^2.
\]
For the inequality, use \(2.71<\sqrt{18}\) and
\(5.51<\sqrt{18}\log12\). If the group is trivial, the
assertion holds without any generators.
\end{proof}

\begin{theorem}\label{thm:bounded-generators}
Let \(N\) be an admissible prime input, $K=\mathbb{Q}(\sqrt{3})$, $\varepsilon=2+\sqrt{3}$ and $\mathfrak{f}=N \mathcal{O}_{K}$. Assume ERH. Put
\begin{equation}\label{eq:H}
 H=20\ell+50.
\end{equation}
The nonzero images of
\begin{equation}\label{eq:search-square}
 a+b\sqrt3,\qquad a,b\in\Z,\qquad |a|,|b|\le H,
\end{equation}
generate \((\calO_K/N\calO_K)^\times\cong\FF_{N^2}^\times\).
\end{theorem}
\begin{proof}
Since $\mathfrak f$ has no infinite part and $K$ has class number
one, the ray class exact sequence
\cite[Chapter~V, Theorem~1.7]{milneCFT} reduces to
\begin{equation}\label{eq:ray-sequence}
 \calO_K^\times
 \xrightarrow{\rho}
 (\calO_K/ N \mathcal{O}_{K})^\times
 \xrightarrow{\theta}
 \Cl_{\mathfrak f}(K)
 \xrightarrow{}
 1.
\end{equation}
Here $\mathfrak{f}_{0}=\mathfrak{f}=N \mathcal{O}_{K}$; $\rho$ maps $u \in \mathcal{O}_{K}^{\times}$ to $u+N \mathcal{O}_{K}$; $\theta$ maps $\alpha+N \mathcal{O}_{K}$ to $[(\alpha)]$, the image of $(\alpha) \in I(\mathfrak{f}_{0})$ in $\mathrm{Cl}_{\mathfrak{f}}(K)$. One may also verify exactness directly
from the definitions of the maps above and the fact that
all ideals are principal.

Let $S=\{\mathfrak q_1,\ldots,\mathfrak q_M\}$ be a set of prime ideals coprime to $\mathfrak f$ whose classes generate $\operatorname{Cl}_{\mathfrak f}(K)$ and whose norms satisfy \eqref{eq:kappa}. 
For each $1 \leq i \leq M$, let $\pi_{i}$ be any generator of $\mathfrak{q}_{i}$, and set $S^{\prime}=\{ \pi_{i} \ | \ 1 \leq i \leq M \}$. By the exactness of Eq. \eqref{eq:ray-sequence} and the definitions of the maps $\rho$ and $\theta$ above, the images of $S^{\prime} \cup \mathcal{O}_{K}^{\times}$ in ${(\mathcal{O}_{K} / N \mathcal{O}_{K})}^{\times}$ generate ${(\mathcal{O}_{K} / N \mathcal{O}_{K})}^{\times}$. 

Now we choose suitable generators $\pi_{i}$ with relatively small coefficients. We adopt the notation of \cref{lem:ray-bound} and omit the indices $i$ of $\mathfrak{q}_{i}=(\pi_{i})$ for simplicity. For each prime ideal \(\mathfrak q=(\pi) \in S\), put
\(r=\mathrm N\mathfrak q=|\mathrm N_{K/\Q}(\pi)|\). Thus $r \leq \kappa_{N}$ by the definition of $S$.
Let \(\sigma_1,\sigma_2\) be the real embeddings, with
\(\sigma_1(\varepsilon)=\varepsilon>1\). An integer \(j\)
can be chosen so that
\begin{equation} \label{eq:suitable_generator}
 \varepsilon^{-\frac{1}{2}}\sqrt r
 \le |\sigma_1(\varepsilon^j\pi)|
 \le\varepsilon^{\frac{1}{2}}\sqrt r.
\end{equation}
Indeed, round \(\frac{\log(\frac{\sqrt r}{|\sigma_1(\pi)|})}{\log\varepsilon}\)
to a nearest integer. Set $\pi^{\prime}=\varepsilon^{j} \pi$ and write $\pi^{\prime}=a+b \sqrt{3}$, where $a,b \in \mathbb{Z}$. Thus Eq. \eqref{eq:suitable_generator} becomes $$\varepsilon^{-\frac{1}{2}}\sqrt r
 \le |\sigma_1(\pi^{\prime})|=|a+b \sqrt{3}|
 \le\varepsilon^{\frac{1}{2}}\sqrt r.$$ Since $r=|\mathrm N_{K/\Q}(\pi)|=|\mathrm N_{K/\Q}({\pi}^{\prime})|=|\sigma_{1}(\pi^{\prime})| \cdot |\sigma_{2}(\pi^{\prime})|$, we have $$|a-b \sqrt{3}|=|\sigma_{2}(\pi^{\prime})|=\frac{r}{|\sigma_{1}(\pi^{\prime})|} \leq \frac{r}{\varepsilon^{-\frac{1}{2}} \sqrt{r}}=\varepsilon^{\frac{1}{2}} \sqrt{r}.$$
 Since $|a|+\sqrt{3}|b|=\max \{ |a+b \sqrt{3}|, |a-b \sqrt{3}| \}$, $\sqrt{\varepsilon}<2$ and $r \leq \kappa_{N}$, we have $$|a|+\sqrt{3}|b| \leq \varepsilon^{\frac{1}{2}} \sqrt{r} \leq 2 \sqrt{\kappa_{N}},$$
 so 
\[
 |a|\le2\sqrt{\kappa_N} \quad \text{and} \quad
 |b|\le\frac{2\sqrt{\kappa_N}}{\sqrt3}.
\]
Moreover,
\[
 2\sqrt{\kappa_N}
 =2\sqrt{18}(\log144+2\log N)
 <9(5+2\ell)=18\ell+45<H.
\]
Thus \(\pi'\) satisfies the bound in Eq. \eqref{eq:search-square}. Moreover, $-1$ and $2+\sqrt{3}$ also satisfy the same bound, and they generate $\mathcal{O}_{K}^{\times}$. Note also that $\pi^{\prime}$, like $-1$ and $2+\sqrt{3}$, has a nonzero image in ${(\mathcal{O}_{K} / N \mathcal{O}_{K})}$ since $\mathfrak{q}=(\pi^{\prime}) \in I(\mathfrak{f}_{0})$ is coprime to $N \mathcal{O}_{K}$. Hence the images of the elements of $\{ \pi_{i}^{\prime} \ | \ 1 \leq i \leq M \} \cup \{ -1, 2+\sqrt{3} \}$ in ${(\mathcal{O}_{K} / N \mathcal{O}_{K})}^{\times}$, which generate ${(\mathcal{O}_{K} / N \mathcal{O}_{K})}^{\times}$, are among the nonzero images in Eq. \eqref{eq:search-square}. This completes the proof.
\end{proof}

\begin{corollary}\label[corollary]{cor:nonresidue}
Under the hypotheses of \cref{thm:bounded-generators}, at
least one pair with \(|a|,|b|\le H\) has a nonzero image
\(\xi=a+bt\in\calA_N\) and satisfies
\begin{equation}\label{eq:nonresidue}
 \xi^E\ne1,\qquad E=\frac{N^2-1}{p}.
\end{equation}
\end{corollary}
\begin{proof}
In the cyclic group \(\FF_{N^2}^\times\), the elements
satisfying \(\xi^E=1\) form the subgroup of \(p\)-th powers,
of index \(p\). A generating set for the whole group cannot
be contained in this proper subgroup.
\end{proof}

The search is therefore over all integer pairs in
\eqref{eq:search-square}. Both coefficients are varied.
The number field and ray class group are used only in the
existence proof. The computation itself consists of modular
arithmetic in the fixed algebra \(\calA_N\). 

Next we show how an element in $G_N$ whose order has $p$-adic valuation exactly \(n\) can be derived from a $p$-th power nonresidue in $\mathbb F_{N^2}$.

Let $\xi=a+bt$ have invertible norm $d=a^2-3b^2$ modulo $N$, and suppose that $\xi$ satisfies \eqref{eq:nonresidue}. Set
\[
 v=\frac{\xi}{\overline\xi}=(a^2+3b^2+2abt)d^{-1}.
\]
If $N$ is prime, \cref{lem:frobenius} gives $v=\xi^{1-N}$, and hence
\[
 v^{L/p}=\xi^{-(N^2-1)/p}=\xi^{-E}\ne1
\]
by \eqref{eq:nonresidue}. Since $v\in G_N$ and $|G_N|=L$, it follows that $v_p(\operatorname{ord}(v))=n$.

Now we can construct the element $w\in G_N$ of order $F$. 
Define
\begin{equation}\label{eq:combine}
 g_2=\alpha^{p^nR},\qquad
 g_p=v^{2^sR},\qquad w=g_2g_p.
\end{equation}

\begin{lemma}\label[lemma]{lem:conversion}
Let \(N\) be an admissible prime input, and suppose that
\(\xi\in\calA_N^\times\) satisfies \eqref{eq:nonresidue}.
Then the element \(w\) in \eqref{eq:combine} has norm one
and order \(F\). Writing \(w=\frac{x+yt}{2}\) gives a certificate
satisfying \eqref{eq:certificate}. These assertions are
unconditional.
\end{lemma}
\begin{proof}
Because $\gcd(2^sR,p)=1$ and ord$(v)\mid L=2^sRp^n$, raising $v$ to \(2^sR\) removes every
part of its order coprime to \(p\), and preserves the full
\(p\)-part. Thus \(\ord(g_p)=p^n\).
Similarly, \cref{lem:alpha} and the odd exponent \(p^nR\)
give \(\ord(g_2)=2^s\). The two elements commute and have
coprime orders, so their product $w$ has order \(F\) and norm
one. By \cref{lem:local-group}, $G_N$ is cyclic and hence has a unique element of order $2$, namely $-1$. Since $w$ has order $F$, we have
$w^{F/2}=-1$. As $\gcd(R,F)=1$, it follows that
$w^{L/2}=-1$ and $w^{L/p}\ne 1$.
The proof of the implication (ii) $\Rightarrow$ (i) 
in \cref{thm:order-criterion} now gives \eqref{eq:certificate}.
\end{proof}

Now we present the deterministic algorithm under ERH.

This algorithm uses the verifier defined above and searches all integer pairs in \eqref{eq:search-square} until a desired $\xi$ is obtained. Each \textbf{return} terminates the entire algorithm.

\begin{algorithm}[H]
\small
\caption{A deterministic primality test under ERH}
\label{alg:det}
\begin{algorithmic}[1]
\Require An admissible input \(N,p\).
\Ensure \(\Prime\) with a certificate or \(\Composite\).
\State Compute \(L,s,n,F,R\) and \(\ell=\lceil\log_2N\rceil\).
\State \(H\gets20\ell+50\), \(E\gets\frac{N^2-1}{p}\). \vspace{2pt}
\State \textbf{if} \(3\mid N\), \textbf{return} \(\Composite\), with factor \(3\).
\If{\(s=2\)}
  \State \(\delta\gets3^{\frac{N-3}{4}}\bmod N\).
  \State \textbf{if} \(3\delta^2\not\equiv-1\pmod N\), \textbf{return} \(\Composite\).
  \State \(\alpha\gets\delta t\).
\Else
  \State \(\alpha\gets2+t\).
\EndIf
\State \(g_2\gets\alpha^{p^nR}\) in \(\calA_N\).
\For{\(a=-H,-H+1,\ldots,H\)}
  \For{\(b=-H,-H+1,\ldots,H\)}
    \State \(d\gets a^2-3b^2\bmod N\), \(g\gets\gcd(d,N)\).
    \State \textbf{if} \(1<g<N\), \textbf{return} \(\Composite\), with factor \(g\).
    \If{\(g=1\)}
      \State \(\xi\gets a+bt\) in \(\calA_N\).
      \If{\(\xi^E\ne1\)}
        \State \(v\gets(a^2+3b^2+2ab\,t)d^{-1}\).
        \State \(g_p\gets v^{2^sR}\), \(w\gets g_2g_p\).
        \State Write \(w=c+et\) and set \((x,y)\gets(2c,2e)\bmod N\).
        \If{\(\Verify(N,p,x,y)\) accepts}
          \State \Return \(\Prime\), with certificate \((x,y)\).
        \EndIf
        \State \Return \(\Composite\), with certificate \((a,b,x,y)\).
      \EndIf
    \EndIf
  \EndFor
\EndFor
\State \Return \(\Composite\). \Comment{The justification of this return uses ERH.}
\end{algorithmic}
\end{algorithm}

Pairs with \(g=N\) are skipped, as are pairs with \(g=1\)
and \(\xi^E=1\). If \(g=1\) and \(\xi^E\ne1\), the
constructed certificate must pass when \(N\) is prime, by
\cref{lem:conversion}. Thus failure of that verification
already proves compositeness, and no further search is needed.

\begin{theorem}\label{thm:det-correctness}
In \cref{alg:det}, every \(\Prime\) output and every \(\Composite\) output before exhaustion of the search are correct unconditionally. Under ERH, the \(\Composite\) output after exhaustion is also correct, so the algorithm is a deterministic primality test for admissible inputs.
\end{theorem}

\begin{proof}
A \(\Prime\) output follows only from acceptance by the
verifier, so \cref{thm:criterion} proves its correctness.
A proper factor proves compositeness immediately. Failure
of \(3\delta^2\equiv-1\pmod N\) proves compositeness by  \cref{lem:alpha}.
If a pair $(a,b)$ has invertible norm and satisfies \(\xi^E\ne1\),
but its constructed certificate fails, \cref{lem:conversion}
excludes primality. Thus the outputs on lines 3, 6, 15, 23, and 25 are unconditionally correct.

Now assume ERH and suppose that \(N\) is prime. The
preliminary checks succeed, and no gcd computed by the algorithm can
be a proper factor. By \cref{cor:nonresidue}, at least one pair in the search has a nonzero image \(\xi\) satisfying \(\xi^E\ne1\). This pair leads to the construction of a primality certificate, which must pass verification by \cref{lem:conversion}. Hence, for every prime input, the algorithm
returns \(\Prime\) before the search is exhausted. Reaching the final
return because of exhaustion therefore excludes primality under ERH.
\end{proof}

\begin{theorem}\label{thm:det-complexity}
For an admissible input, the bit complexity of 
\cref{alg:det} is $ O\bigl(\ell^4\log\ell\bigr)$.
\end{theorem}

\begin{proof}
The parameters and preliminary powers, including
\(g_2=\alpha^{p^nR}\), are computed once in
\(O(\ell^2\log\ell)\) bit operations. The square in
\eqref{eq:search-square} contains \(O(\ell^2)\) pairs $(a,b)$.
For each pair, computing $d$ and $\gcd(d,N)$ costs \(O(\ell(\log\ell)^2)\) 
bit operations. The exponent 
\(E=\frac{N^2-1}{p}\) has \(O(\ell)\) bits, so testing
\(\xi^E=1\) costs \(O(\ell^2\log\ell)\).
The total cost of all candidate tests is therefore
\(O(\ell^4\log\ell)\).

Certificate construction and verification are performed for at most one candidate pair. Upon finding the first pair \((a,b)\) with invertible norm and \(\xi^E\ne 1\), the algorithm constructs a candidate certificate. It then returns PRIME if verification succeeds and COMPOSITE otherwise, terminating in either case. 
The inverse, the power \(v^{2^sR}\), and certificate
verification cost a further \(O(\ell^2\log\ell)\).
All these operations are defined over a composite modulus,
so the bound holds for every admissible input.
\end{proof}

\begin{remark}
By the proof of \cref{thm:det-complexity}, \cref{alg:det} uses $O((T+1)\ell^2\log\ell)$ bit operations when it examines $T$ candidate pairs $(a,b)$. In Experiments I--III, $T\le4$ for every prime input.

\end{remark}

\section{Our experiments}
\label{sec:Experiments}

\subsection{Exhaustive searches for smaller counterexamples to the original claim}
\label{subsec:counterexample-search}

To see whether the original claim has counterexamples with
smaller $p$ or smaller $N$, we conducted exhaustive searches over the following three bounded ranges:
\[
\begin{aligned}
\text{(A)}\quad &3\le n\le5,\quad p\le200000,\quad k\le500;\\
\text{(B)}\quad &n=3,\quad p\le1000,\quad
                 \text{all admissible }k;\\
\text{(C)}\quad &N\le10^{17},\quad
                 \text{all admissible parameters}.
\end{aligned}
\]
In each range, the parameters satisfy the assumptions of the original
problem: $N=8kp^n-1$, $p\ne3$ is prime, $n>2$ and $k>0$ are integers,
$3\nmid k$, and $8k<p^n$.

The search procedure was as follows. We first applied a
small-prime sieve. An input was discarded at this stage only
if a prime divisor $q\leq 199$ of $N$ certified that
$S_{n-2}\not\equiv 0\pmod q$.
For each remaining input, we evaluated $S_{n-2}$ modulo $N$
and discarded the input if
$S_{n-2}\not\equiv 0\pmod N$.

For inputs satisfying $S_{n-2}\equiv 0\pmod N$, we proceeded
as follows. If $p=2$, the primality of $N$ followed directly
from \cref{thm:original}\textup{(ii)}. For odd $p$, we further evaluated
$S_{n-3}$ modulo $N$. If $S_{n-3}\not\equiv 0\pmod N$,
\cref{thm:original}\textup{(iii)} certified $N$ as prime, with certificate
$(x,y)=(4,2)$. If both terms vanished modulo $N$, we ran
up to six independent trials of \cref{alg:random}, stopping as
soon as a conclusive result was obtained. \cref{alg:det} was
invoked only if all six trials returned \(\Inconclusive\).

The three searches were conducted independently from scratch.
In particular, the search over range~(C) did not reuse any
results from ranges~(A) or~(B). No composite integer $N$
satisfying $S_{n-2}\equiv 0\pmod N$ was found in any of the
three ranges. Table~\ref{tab:counterexample-search} summarizes the results. All counts refer to parameter triples $(p,n,k)$, with different
representations of the same integer $N$ counted separately.
Every input satisfying the terminal congruence was
certified prime, and no invocation of \cref{alg:det} reached
line~30. Consequently, the conclusions of these searches
are unconditional.

\begin{table}[htbp]
  \centering
  \small
  \begin{tabular}{@{}lrrr@{}}
    \toprule
    Quantity & Range (A) & Range (B) & Range (C) \\
    \midrule
    Admissible parameter triples
      & $18\,016\,473$ & $3\,041\,760\,986$ & $2\,693\,492\,881$ \\
    Zero final term
      & $546\,524$ & $117\,785\,217$ & $109\,032\,448$ \\
    Two consecutive zero terms
      & $111$ & $161\,628$ & $1\,178\,512$ \\
    Certified by the randomized stage
      & $110$ & $159\,081$ & $1\,142\,670$ \\
    Certified by deterministic fallback
      & $1$ & $2\,547$ & $35\,842$ \\
    Counterexamples found
      & $0$ & $0$ & $0$ \\
    Total running time (s)
      & $12.95$ & $307.99$ & $269.25$ \\
    \bottomrule
  \end{tabular}
    \caption{Results of the exhaustive searches for counterexamples.}
  \label{tab:counterexample-search}
\end{table}

\subsection{Other computational experiments}
\label{subsec:computational Experiments}
To evaluate the practical efficiency of our two algorithms on different classes of integers, we designed three sets of experiments. Experiment I covers 20,129 instances obtained by exhaustively enumerating small parameter values. Experiment II uses 10,080 inputs of varying sizes, and Experiment III uses 30 large inputs. Next we introduce the experimental setup and show the results.
\subsubsection{Experimental setup and results}
Before running our algorithms, we initially determined the inputs as primes or composites as follows. In Experiment I, trial division provided exact prime or composite labels. In Experiments II and III, GMP probable-prime tests selected prime candidates, whose primality was subsequently certified by our deterministic algorithm. Composite inputs were certified in advance by a nontrivial factor or a Miller–Rabin witness in Experiment II, and by a Miller–Rabin witness in Experiment III. Preliminary screening and independent certificate checks were excluded from the reported running times.

We ran both algorithms in all three experiments. The randomized algorithm was executed at most six times, with a new trial invoked only if the preceding trial returned \(\Inconclusive\). The procedure terminated if all six trials returned \(\Inconclusive\). Both algorithms began by testing whether $3\mid N$.
We used Python 3.12.14, gmpy2 2.3.2 and GMP 6.3.0 on an Intel Core i7-14700 under Windows 11. We ran each algorithm three times on each input in a single sequential process. We report the median running time over the three runs. 
The source code, usage instructions, and recorded results for the construction in Section~\ref{sec:counterexample}, the exhaustive searches for counterexamples in bounded ranges in Section~\ref{subsec:counterexample-search}, and Experiments~I--III in Section~\ref{subsec:computational Experiments} are available at \url{https://github.com/Shiyicollab/primality-experiments}.

We now present Experiments I--III and their results. In each family, $(p,n,s)$ is fixed and the inputs are obtained by varying $R$. 

Experiment I uses all combinations of $p\in\{5,7,11,13\}$, $n\in\{1,2\}$ and $s\in\{2,3,4\}$, giving 24 families. For each family, we enumerate all integers $1\le R<B(F)$ with $\gcd(R,6p)=1$. 
The test set contains 20,129 parameter instances:
2,404 prime and 17,725 composite instances,
representing 19,814 distinct integers. An integer may occur with more than one value of the prime parameter $p$. The randomized procedure returned \(\Prime\) on 2,337 instances and \(\Composite\) on 12,516 instances. The result was inconclusive for 67 prime and 5,209 composite instances. 

Table~\ref{tab:exp1-results} shows the results of Experiment I. In this table, the subscripts \(P\) and \(C\) denote the prime and composite cases, respectively. $m_P,m_C$ count instances. The entries $D_P,R_P,D_C,R_C$ give the median running times of the deterministic algorithm and the randomized procedure (up to six trials) for each input type. The entries $U_P,U_C$ count inconclusive outputs after six randomized trials.
\begin{table}[htbp]\centering\small
\setlength{\tabcolsep}{5pt}
\begin{tabular}{rrrrrrrrr}\toprule
$p$ & $m_P$ & $m_C$ & $D_P$ & $R_P$ & $D_C$ & $R_C$ & $U_P$ & $U_C$ \\\midrule
5 & 229 & 1109 & 0.0348 & 0.0189 & 0.0022 & 0.0018 & 12 & 271 \\
7 & 366 & 2314 & 0.0386 & 0.0198 & 0.0024 & 0.0019 & 14 & 661 \\
11 & 771 & 5940 & 0.0426 & 0.0216 & 0.0023 & 0.0019 & 17 & 1774 \\
13 & 1038 & 8362 & 0.0443 & 0.0212 & 0.0025 & 0.0020 & 24 & 2503 \\
All & 2404 & 17725 & 0.0425 & 0.0206 & 0.0024 & 0.0020 & 67 & 5209 \\
\bottomrule\end{tabular}
\caption{Results of Experiment I. Median times are in milliseconds.}
\label{tab:exp1-results}
\end{table}

In Experiment I, the average number of candidate pairs \((a,b)\) examined by the deterministic algorithm for prime inputs was 1.104, with a maximum of 4. The first pair sufficed for 2,178 of the 2,404 prime inputs (90.60\%).  
For composite inputs, 11,099 instances were identified as composite before any pair \((a,b)\) was examined. A further 6,615 instances were identified after examining one pair, while only 11 required more than one pair. With early exits counted as zero pairs, the mean was 0.389 pairs per composite instance, with a maximum of 194 attained at \(N=1693999\). No instance exhausted the prescribed candidate range.
\FloatBarrier

In Experiment II, the target bit length of $N$ is $t$. For each $t\in\{128,256,512,1024,2048,4096\}$, we selected 30 families:
\begin{enumerate}
\renewcommand{\theenumi}{(\roman{enumi})}
\renewcommand{\labelenumi}{\theenumi}
\item Twenty large-$n$ families use all combinations of
$p\in\{5,17,101,1009\}$ and $s\in\{2,3,4,8,16\}$, with
$n=\max(1,\operatorname{round}(\frac{\frac{t}{2}-s-1}{\log_2p}))$.
\item Ten large-$p$ families use $n\in\{1,2\}$ and the same five values of $s$.
A certified prime $p$ is constructed near $2^{\frac{\frac{t}{2}-s-1}{n}}$.
\end{enumerate}
There are thus 180 families, each containing three groups with a total of 56 inputs. 
\begin{enumerate}[label=(\alph*)]
\item 30 inputs obtained by uniformly sampling distinct
admissible integers $R$ from $[1,B(F))$.
\item 18 balanced inputs obtained by uniformly sampling integers $R$ at random within each of the three intervals
\[
[\frac{F}{4},\frac{F}{2}), \qquad [F,2F), \qquad [5F,B(F)).
\]
In each interval, a candidate $R$ is discarded if it is not admissible or has already been selected, or if $N=FR-1$ has a prime divisor at most $10{,}000$. Sampling continues until 3 prime inputs and 3 composite inputs have been collected from that interval, giving 6 inputs per interval and 18 inputs in total.
\item 8 boundary inputs corresponding to the 8 largest
admissible integers $R<B(F)$. 
\end{enumerate}
The three groups contain 5,400, 3,240 and 1,440 inputs, respectively. For each $t$, there are 900 uniform, 540 balanced and 240 boundary inputs. In particular, group (b) has 270 primes and 270 composites for every $t$.

Tables~\ref{tab:uniform},~\ref{tab:balanced} and~\ref{tab:boundary} show the results of Experiment II. The notation is the same as before.
\begin{table}[H]\centering\small
\setlength{\tabcolsep}{5pt}
\begin{tabular}{rrrrrrrrr}\toprule
$t$ & $m_P$ & $m_C$ & $D_P$ & $R_P$ & $D_C$ & $R_C$ & $U_P$ & $U_C$ \\\midrule
128 & 16 & 884 & 0.230 & 0.074 & 0.005 & 0.005 & 0 & 326 \\
256 & 11 & 889 & 0.593 & 0.170 & 0.010 & 0.007 & 0 & 313 \\
512 & 3 & 897 & 1.741 & 0.401 & 0.013 & 0.012 & 0 & 337 \\
1024 & 1 & 899 & 7.068 & 1.630 & 0.028 & 0.027 & 0 & 328 \\
2048 & 1 & 899 & 35.358 & 37.731 & 1.683 & 0.134 & 0 & 345 \\
4096 & 0 & 900 & -- & -- & 0.274 & 0.269 & 0 & 313 \\
\bottomrule\end{tabular}
\caption{Results for group (a) in Experiment II. Median times are in milliseconds.}
\label{tab:uniform}
\end{table}

\begin{table}[H]\centering\small
\setlength{\tabcolsep}{5pt}
\begin{tabular}{rrrrrrrrr}\toprule
$t$ & $m_P$ & $m_C$ & $D_P$ & $R_P$ & $D_C$ & $R_C$ & $U_P$ & $U_C$ \\\midrule
128 & 270 & 270 & 0.226 & 0.105 & 0.220 & 0.324 & 6 & 270 \\
256 & 270 & 270 & 0.601 & 0.223 & 0.587 & 0.844 & 3 & 270 \\
512 & 270 & 270 & 1.733 & 0.774 & 1.722 & 2.407 & 9 & 270 \\
1024 & 270 & 270 & 7.100 & 1.857 & 7.093 & 9.792 & 5 & 270 \\
2048 & 270 & 270 & 42.370 & 18.848 & 42.357 & 57.962 & 2 & 269 \\
4096 & 270 & 270 & 234.025 & 105.130 & 233.870 & 322.277 & 9 & 270 \\
\bottomrule\end{tabular}
\caption{Results for group (b) in Experiment II. Median times are in milliseconds.}
\label{tab:balanced}
\end{table}

\begin{table}[H]\centering\small
\setlength{\tabcolsep}{5pt}
\begin{tabular}{rrrrrrrrr}\toprule
$t$ & $m_P$ & $m_C$ & $D_P$ & $R_P$ & $D_C$ & $R_C$ & $U_P$ & $U_C$ \\\midrule
128 & 7 & 233 & 0.303 & 0.075 & 0.005 & 0.004 & 0 & 85 \\
256 & 3 & 237 & 0.649 & 0.178 & 0.007 & 0.007 & 0 & 91 \\
512 & 2 & 238 & 1.956 & 0.698 & 0.013 & 0.012 & 0 & 88 \\
1024 & 1 & 239 & 6.129 & 8.105 & 0.029 & 0.027 & 0 & 87 \\
2048 & 0 & 240 & -- & -- & 0.089 & 0.082 & 0 & 92 \\
4096 & 1 & 239 & 249.977 & 274.292 & 0.535 & 0.273 & 0 & 87 \\
\bottomrule\end{tabular}
\caption{Results for group (c) in Experiment II. Median times are in milliseconds.}
\label{tab:boundary}
\end{table}

In Experiment II, the average number of candidate pairs $(a,b)$ examined by the deterministic algorithm for prime inputs was
1.052, with a maximum of 4. The first pair sufficed for 1,593 of the 1,666 prime inputs (95.62\%). For composite inputs, 4,460 instances were identified before any pair \((a,b)\) was examined, and the remaining 3,954 were identified upon examination of the first pair. With early exits counted as zero pairs, the mean was 0.470 pairs per composite input, with a maximum of one. No input exhausted the prescribed candidate range. 

Experiment III was conducted on large integers. It involved three parameter classes, each with ten inputs. The six profiles
use $(t,s)=(8192,2),(8192,3),(16384,4),(16384,8),(16384,3),(32768,3)$ and the low, middle, low, high, middle and high $\frac{R}{F}$ bands, respectively. The first four profiles each contribute one prime and one composite. The fifth contributes a prime and the sixth a composite. Thus each class has five primes and five composites. For the small-$p$ class, we use
$p=5,17,101,7,31,13$ and determine $n$ by the scale formula. For the large-$p$ class, we use $n=1,2,1,2,3,2$ and construct $p$ near $2^{(t/2-s-1)/n}$, as in Experiment II. For the intermediate-$p$ class, we set $n=\operatorname{round}\sqrt{\frac{t}{2}-s-1}$ and use the same prime-construction rule, making $n$ and $\log_2p$ comparable. 

Tables~\ref{tab:ps},~\ref{tab:pi} and~\ref{tab:pb} give the results for each input in Experiment III. $\ell_N,\ell_p$ are the bit lengths of $N,p$. IDs encode the class, profile and primality. The Pairs column gives the number of candidate pairs $(a,b)$ examined. The Line column indicates where the deterministic algorithm stops. D and R6 give the times in seconds for the deterministic algorithm and the randomized procedure, respectively. P, C and U denote 
prime, composite, and inconclusive outcomes after up to six randomized trials. 

\newcommand{\compactexperimenttable}{%
  \centering
  \footnotesize
  \setlength{\tabcolsep}{3pt}%
  \renewcommand{\arraystretch}{0.9}%
  \captionsetup{font=footnotesize,skip=3pt,position=bottom}%
  \setlength{\belowcaptionskip}{0pt}%
}

\begin{table}[H]
\compactexperimenttable
\begin{tabular}{lrrrrcrrrrc}
\toprule
ID & $\ell_N$ & $\ell_p$ & $n$ & $s$ & Truth
   & Pairs & Line & D & R6 & Trials/output \\
\midrule
S1P & 8190  & 3 & 1763 & 2 & P & 1 & 23 & 1.097  & 0.881  & 3/P \\
S1C & 8190  & 3 & 1763 & 2 & C & 0 & 6  & 0.070  & 2.277  & 6/U \\
S2P & 8190  & 5 & 1001 & 3 & P & 1 & 23 & 1.326  & 1.187  & 4/P \\
S2C & 8190  & 5 & 1001 & 3 & C & 1 & 25 & 1.398  & 1.859  & 6/U \\
S3P & 16386 & 7 & 1230 & 4 & P & 1 & 23 & 7.847  & 1.742  & 1/P \\
S3C & 16386 & 7 & 1230 & 4 & C & 1 & 25 & 19.245 & 21.405 & 6/U \\
S4P & 16386 & 3 & 2915 & 8 & P & 1 & 23 & 7.872  & 1.753  & 1/P \\
S4C & 16386 & 3 & 2915 & 8 & C & 1 & 25 & 19.149 & 22.878 & 6/U \\
S5P & 16385 & 5 & 1653 & 3 & P & 1 & 23 & 7.865  & 5.252  & 3/P \\
S6C & 32773 & 4 & 4427 & 3 & C & 1 & 25 & 96.132 & 73.946 & 6/U \\
\bottomrule
\end{tabular}
\caption{Small $p$, large $n$: ten large inputs. Times are in seconds.}
\label{tab:ps}
\end{table}

\begin{table}[H]
\compactexperimenttable
\begin{tabular}{lrrrrcrrrrc}
\toprule
ID & $\ell_N$ & $\ell_p$ & $n$ & $s$ & Truth
   & Pairs & Line & D & R6 & Trials/output \\
\midrule
M1P & 8189  & 64  & 64  & 2 & P & 1 & 23 & 1.104  & 0.589   & 2/P \\
M1C & 8189  & 64  & 64  & 2 & C & 0 & 6  & 0.069  & 1.802   & 6/U \\
M2P & 8191  & 64  & 64  & 3 & P & 1 & 23 & 1.324  & 0.595   & 2/P \\
M2C & 8191  & 64  & 64  & 3 & C & 1 & 25 & 1.374  & 1.841   & 6/U \\
M3P & 16381 & 91  & 90  & 4 & P & 1 & 23 & 7.713  & 1.725   & 1/P \\
M3C & 16381 & 91  & 90  & 4 & C & 1 & 25 & 14.969 & 10.726  & 6/U \\
M4P & 16385 & 91  & 90  & 8 & P & 1 & 23 & 7.870  & 1.753   & 1/P \\
M4C & 16385 & 91  & 90  & 8 & C & 1 & 25 & 18.951 & 25.280  & 6/U \\
M5P & 16383 & 91  & 90  & 3 & P & 1 & 23 & 7.664  & 5.142   & 3/P \\
M6C & 32769 & 128 & 128 & 3 & C & 1 & 25 & 98.768 & 119.470 & 6/U \\
\bottomrule
\end{tabular}
\caption{Intermediate: ten large inputs. Times are in seconds.}
\label{tab:pi}
\end{table}

\begin{table}[H]
\compactexperimenttable
\begin{tabular}{lrrrrcrrrrc}
\toprule
ID & $\ell_N$ & $\ell_p$ & $n$ & $s$ & Truth
   & Pairs & Line & D & R6 & Trials/output \\
\midrule
L1P & 8189  & 4094 & 1 & 2 & P & 1 & 23 & 0.964  & 0.592  & 2/P \\
L1C & 8189  & 4094 & 1 & 2 & C & 0 & 6  & 0.186  & 4.192  & 6/U \\
L2P & 8191  & 2047 & 2 & 3 & P & 1 & 23 & 1.256  & 0.875  & 3/P \\
L2C & 8191  & 2047 & 2 & 3 & C & 1 & 25 & 2.989  & 4.240  & 6/U \\
L3P & 16381 & 8188 & 1 & 4 & P & 1 & 23 & 6.830  & 3.423  & 2/P \\
L3C & 16381 & 8188 & 1 & 4 & C & 1 & 25 & 17.119 & 25.341 & 6/U \\
L4P & 16385 & 4092 & 2 & 8 & P & 1 & 23 & 7.398  & 3.485  & 2/P \\
L4C & 16385 & 4092 & 2 & 8 & C & 1 & 25 & 7.692  & 10.977 & 6/U \\
L5P & 16383 & 2730 & 3 & 3 & P & 1 & 23 & 7.432  & 1.713  & 1/P \\
L6C & 32769 & 8191 & 2 & 3 & C & 1 & 25 & 44.074 & 69.764 & 6/U \\
\bottomrule
\end{tabular}
\caption{Large $p$, small $n$: ten large inputs. Times are in seconds.}
\label{tab:pb}
\end{table}

In Experiment III, the deterministic algorithm classified all prime inputs and composite inputs with $s\ge3$ after examining a single pair $(a,b)$. Composite inputs with $s=2$ were identified at line 6 before any pair was examined.

Table~\ref{tab:compositeness exits} records the number of composite instances for which Algorithm~\ref{alg:det} returns COMPOSITE at each indicated line in Experiments~I--III.
\begin{table}[htbp]\centering\small
\setlength{\tabcolsep}{5pt}
\begin{tabular}{rlrrr}\toprule
Line & Composite exit & I & II & III \\\midrule
3 & $3\mid N$ & 10070 & 3453 & 0 \\
6 & Scalar check fails & 1029 & 1007 & 3 \\
15 & Proper norm gcd & 1956 & 565 & 0 \\
25 & Certificate verification fails & 4670 & 3389 & 12 \\
30 & Search exhausted & 0 & 0 & 0 \\
\bottomrule\end{tabular}
\caption{Final compositeness exits.}
\label{tab:compositeness exits}
\end{table}

\FloatBarrier

\subsubsection{Analysis of the results}
Although the deterministic algorithm has a large search space, it typically stops well before exhausting it. For all prime inputs, the deterministic algorithm found a certificate after testing at most 4 pairs \((a,b)\). The experimental results indicate that finding a primality certificate is quite easy in practice.

The deterministic algorithm also exhibited effective early termination on composite inputs. Table~\ref{tab:compositeness exits} shows that the deterministic algorithm identified 15,562 of the 26,154 composite instances before examining any pair. Only 11 of the 26,154 composite instances required more than one pair, and no composite inputs were identified after exhausting all candidate pairs without a certificate.

Finally, the two algorithms exhibited complementary practical
advantages. The randomized procedure certified 3,984 of the
4,085 prime instances (97.53\%) within six trials and typically
ran faster than the deterministic algorithm on prime inputs.
For the 15 large composite inputs, the deterministic algorithm
was faster in 13 cases and correctly identified all 15 composite
inputs, whereas the randomized procedure returned
\(\Inconclusive\) in all 15 cases.
The deterministic algorithm correctly classified all inputs
on which the randomized procedure was inconclusive.
These results support using the deterministic algorithm as the
final decision procedure when a definitive classification is required.

\section*{Acknowledgments}
The authors thank ChatGPT for assistance with some of the mathematical work presented in this paper. The authors subsequently verified the argument and take full responsibility for the final content.

\Needspace{16\baselineskip}


\begin{thebibliography}{9}
\raggedright
\bibitem{AKS}
M. Agrawal, N. Kayal, and N. Saxena,
\emph{PRIMES is in P},
Annals of Mathematics (2) \textbf{160} (2004), no.~2, 781--793.
\href{https://doi.org/10.4007/annals.2004.160.781}
{doi:10.4007/annals.2004.160.781}.

\bibitem{APR}
L. M. Adleman, C. Pomerance, and R. S. Rumely,
\emph{On distinguishing prime numbers from composite numbers},
Annals of Mathematics (2) \textbf{117} (1983), no.~1, 173--206.

\bibitem{BS}
J. Buchmann and V. Shoup,
\emph{Constructing nonresidues in finite fields and the extended Riemann
hypothesis},
Mathematics of Computation \textbf{65} (1996), no.~215, 1311--1326.
\href{https://doi.org/10.1090/S0025-5718-96-00751-X}
{doi:10.1090/S0025-5718-96-00751-X}.

\bibitem{BZ}
R. P. Brent and P. Zimmermann,
\emph{Modern Computer Arithmetic},
Cambridge University Press, Cambridge, 2010.
\url{https://members.loria.fr/PZimmermann/mca/pub226.html}.

\bibitem{CL}
H. Cohen and H. W. Lenstra, Jr.,
\emph{Primality testing and Jacobi sums},
Mathematics of Computation \textbf{42} (1984), no.~165, 297--330.

\bibitem{DengLv}
Y. Deng and C. Lv,
\emph{Primality test for numbers of the form \(Ap^n+w_n\)},
Journal of Discrete Algorithms \textbf{33} (2015), 81--92.

\bibitem{DengHuang}
Y. Deng and D. Huang,
\emph{Explicit primality criteria for \(h\cdot2^n\pm1\)},
Journal de Th\'eorie des Nombres de Bordeaux
\textbf{28} (2016), no.~1, 55--74.

\bibitem{HvH}
D. Harvey and J. van der Hoeven,
\emph{Integer multiplication in time \(O(n\log n)\)},
Annals of Mathematics (2) \textbf{193} (2021), no.~2, 563--617.
\href{https://doi.org/10.4007/annals.2021.193.2.4}
{doi:10.4007/annals.2021.193.2.4}.

\bibitem{Lehmer}
D. H. Lehmer,
\emph{On Lucas's test for the primality of Mersenne's numbers},
Journal of the London Mathematical Society \textbf{10} (1935), no.~3,
162--165.
\href{https://doi.org/10.1112/jlms/s1-10.3.162}
{doi:10.1112/jlms/s1-10.3.162}.

\bibitem{milneCFT}
J.~S.~Milne,
\emph{Class Field Theory} (v4.03),
2020, viii+287 pp.
Available at \url{https://www.jmilne.org/math/}.

\bibitem{Pedja}
Pedja,
\emph{Primality test for specific class of \(N=8kp^n-1\)},
MathOverflow, Question 361489, May 27, 2020.
With an answer by mathlove, June 2, 2020.
\url{https://mathoverflow.net/questions/361489/primality-test-for-specific-class-of-n-8kpn-1}.

\bibitem{Rosen}
M. I. Rosen,
\emph{A proof of the Lucas--Lehmer test},
The American Mathematical Monthly \textbf{95} (1988), no.~9, 855--856.
\href{https://doi.org/10.2307/2322904}
{doi:10.2307/2322904}.

\bibitem{Sadovnik}
E. V. Sadovnik,
\emph{Testing numbers of the form \(N=2kp^m-1\) for primality},
Discrete Mathematics and Applications
\textbf{16} (2006), no.~2, 99--108.


\bibitem{Stechkin}
S. B. Stechkin,
\emph{Lucas's criterion for the primality of numbers of the form
\(N=h2^n-1\)},
Mathematical Notes \textbf{10} (1971), no.~3, 578--584.


\bibitem{Sun}
Z.-H. Sun,
\emph{Primality tests for numbers of the form \(k\cdot2^m\pm1\)},
The Fibonacci Quarterly \textbf{44} (2006), no.~2, 121--130.



\bibitem{SteinWilliams}
A. Stein and H. C. Williams,
\emph{Explicit primality criteria for \((p-1)p^n-1\)},
Mathematics of Computation \textbf{69} (2000), no.~232, 1721--1734.
\href{https://doi.org/10.1090/S0025-5718-00-01212-6}
{doi:10.1090/S0025-5718-00-01212-6}.



\bibitem{Wes}
B. Wesolowski,
\emph{Generating subgroups of ray class groups with small prime ideals},
The Open Book Series \textbf{2} (2019), no.~1, 461--478.
\href{https://doi.org/10.2140/obs.2019.2.461}
{doi:10.2140/obs.2019.2.461}.

\bibitem{WilliamsZarnke}
H. C. Williams and C. R. Zarnke,
\emph{Some prime numbers of the forms \(2A3^n+1\) and \(2A3^n-1\)},
Mathematics of Computation \textbf{26} (1972), no.~120, 995--998.

\bibitem{Williams1981}
H. C. Williams,
\emph{The primality of certain integers of the form \(2Ar^n-1\)},
Acta Arithmetica \textbf{39} (1981), no.~1, 7--17.



\end{thebibliography}
\end{document}